\documentclass[a4paper,11pt]{article}
\usepackage[text={170mm,254mm}]{geometry}
\usepackage[T1]{fontenc}
\usepackage[utf8]{inputenc}
\usepackage{lmodern}
\usepackage{authblk}
\usepackage[dvipsnames]{xcolor}
\usepackage{amsthm}
\usepackage{mathtools}
\usepackage{amssymb}
\usepackage{enumitem}
\usepackage[hyperfootnotes=true,colorlinks=true]{hyperref}
\hypersetup{colorlinks=true,linkcolor=blue,
    citecolor=magenta,urlcolor=black}
\usepackage{tikz}

\theoremstyle{plain}
\newtheorem{theorem}{Theorem}
\newtheorem{lemma}[theorem]{Lemma}
\newtheorem{proposition}[theorem]{Proposition}
\newtheorem{corollary}[theorem]{Corollary}
\newtheorem{claim}{Claim}
\theoremstyle{definition}

\newtheorem{remark}{Remark}[section]

\newcommand{\V}{\mathrm V}
\newcommand{\E}{\mathrm E}
\newcommand{\C}{\mathrm C}
\newcommand{\K}{\mathrm K}
\newcommand{\ZZ}{\mathbb{Z}}
\newcommand{\bK}{\overline{\K}} 

\newcommand{\Aut}{\mathrm{Aut}}
\newcommand{\Sym}{\mathrm{Sym}}

\newcommand{\val}{\mathrm{val}}

\newcommand{\Neck}{\mathrm N}   
\newcommand{\Hub}{\mathrm H}    

\newcommand{\Mbound}[1]{2\lfloor #1/3 \rfloor + 2}   
\newcommand{\Wbound}[1]{\lceil \frac{2}{3}(#1+1) \rceil}     

\date{December 10, 2026}
\title{Connectivity of graphs with two edge orbits}

\author[1,2]{Nino Ba\v{s}i\'c}
\author[1,2]{Primo\v{z} Poto\v{c}nik\thanks{Corresponding author.
Email:~\url{primoz.potocnik@fmf.uni-lj.si}}\textsuperscript{,}}

\affil[1]{Faculty of Mathematics and Physics, 
University of Ljubljana,\linebreak
Jadranska 19, SI-1000 Ljubljana, Slovenia}

\affil[2]{Institute of Mathematics, Physics and Mechanics,\linebreak
Jadranska 19, SI-1000 Ljubljana, Slovenia}

\begin{document}

\maketitle

\begin{abstract}
In 1970, Watkins and, independently, Mader showed that the vertex-connectivity $\kappa(\Gamma)$, and therefore also the edge-connectivity $\lambda(\Gamma)$, of a connected edge-transitive graph $\Gamma$
equals its minimum valency $\delta(\Gamma)$.
We study the connectivity of finite graphs $\Gamma$ whose automorphism group has at most two orbits on the edges, and show that $\lambda(\Gamma) = \delta(\Gamma)$ for
every such connected graph.
For such graphs, it may still happen that $\kappa(\Gamma) = 1$ even when $\delta(\Gamma)$ is arbitrarily large. However, if $\Gamma$ is regular of valency $d$
and $\kappa(\Gamma) < d$, then either $\Gamma$ is vertex-transitive, in which case a classical bound of Mader and Watkins applies, or its
vertex-connectivity is at least the smallest prime divisor $p$ of $d$. Consequently, the vertex-connectivity of a connected $d$-valent graph with at most two edge orbits is at least $p$ if $d$ is not a prime, 
and at least $\lceil \frac{2}{3}(d+1) \rceil$ if $d$ is a prime. We show that every nontrivial divisor of $d$ occurs as the vertex-connectivity of such a graph that is not vertex-transitive. The former bound is attained for every $d$ that is not a prime. The latter bound is attained for every prime 
$d \equiv 5 \pmod 6$ and for $d = 7$, but it is not attained for any prime $d \equiv 1 \pmod 6$ with $d \ge 13$. Finally, we observe that there are regular 
graphs of every valency at least $3$ that have three edge orbits and edge-connectivity $2$.

\vspace{\baselineskip}

\vspace{\baselineskip}
\noindent
\textbf{Math.\ Subj.\ Class.\ (2020):} 05C40, 05C25
\end{abstract}

\section{Introduction}
\label{sec:intro}

Throughout this paper, all graphs are finite, simple and have at least one edge. For a graph $\Gamma$ and a set $S \subseteq \V(\Gamma)$, let $\partial S$ denote the set of edges of $\Gamma$ with exactly one end-vertex in $S$. The {\em edge-connectivity} $\lambda(\Gamma)$ of a connected graph $\Gamma$ is the smallest size of $\partial S$, where $S$ runs over all non-empty proper subsets of $\V(\Gamma)$. If $\Gamma$ is not complete, then its {\em vertex-connectivity} $\kappa(\Gamma)$ is the smallest size of a set $S \subseteq \V(\Gamma)$ such that $\Gamma - S$ is disconnected, and we let $\kappa(\K_n) = n-1$. Finally, $\delta(\Gamma)$ denotes the minimum valency of $\Gamma$. It is well known and easy to see that $\kappa(\Gamma) \le \lambda(\Gamma) \le \delta(\Gamma)$. We refer the reader to the survey~\cite{HellwigVolkmann2008} for a number of conditions under which equality holds in one or both of these inequalities.

The connectivity of graphs with a large automorphism group is a classical topic. Mader~\cite[Satz~6]{Mader} proved that every connected vertex-transitive graph $\Gamma$ satisfies $\lambda(\Gamma) = \delta(\Gamma)$. Watkins~\cite[Corollary~1A]{Watkins} and, independently, Mader~\cite[Satz~2]{MaderArch} proved that every connected edge-transitive graph $\Gamma$ satisfies $\kappa(\Gamma) = \delta(\Gamma)$, and hence also $\lambda(\Gamma) = \delta(\Gamma)$. The vertex-connectivity of a vertex-transitive graph can be smaller than its valency. However, the proof of~\cite[Theorem~3]{Watkins} shows that a connected vertex-transitive graph of valency $d$ has vertex-connectivity at least $2(d+1)/3$, and Mader~\cite[Satz~3]{MaderArch} proved that every connected vertex-transitive graph $\Gamma$ of valency $d \neq 3$ satisfies
\begin{equation}\label{eq:Mader}
\kappa(\Gamma) \ge 2 \lfloor \tfrac{d}{3} \rfloor + 2, 
\end{equation}
and that, for every $d \ne 3$, equality in (\ref{eq:Mader}) holds for infinitely many graphs. 
Note that Mader's bound is better than Watkins' by one for valencies $d$ divisible by $3$. Lower bounds of this kind on the vertex-connectivity of vertex-transitive graphs have been used, for example, in the study of distinguishing numbers of $4$-valent vertex-transitive graphs~\cite{LehnerVerret2020}. For the connectivity of Cayley graphs, see also Imrich~\cite{Imrich1979}.

It is natural to ask what remains of these results when the automorphism group 
is allowed to have more than one orbit on the vertices or on the edges. Graphs 
whose automorphism group has two orbits on the vertices were considered by 
several authors. Liu and Meng~\cite{LiuMeng2008} constructed connected regular 
graphs with two vertex orbits whose edge-connectivity is smaller than the 
valency, and proved that this cannot happen if the girth of the graph is at 
least $5$ (see also~\cite{YangEtAl2011}). Liang and Meng~\cite{LiangMeng2007} 
proved that $\kappa(\Gamma) = \delta(\Gamma)$ holds for every connected 
bipartite graph $\Gamma$ whose automorphism group is transitive on each of the 
two sets of the bipartition; see also~\cite[Theorem~1.4]{TianMengLiang2012}, 
where such graphs are called half vertex-transitive. 
(Note that the statement of~\cite[Theorem~4]{LiangMeng2007} omitted the 
requirement that the orbits of $\Aut(\Gamma)$ coincide with the two sets of 
the bipartition; however, as pointed out in~\cite{WyseFigi2020}, the statement 
is false without this assumption.)

In this paper we consider graphs whose automorphism group has at most two orbits on the edges and ask which of the classical results mentioned above remain true for them. For edge-connectivity, the answer is that all of them do.

\begin{theorem}\label{thm:edge}
Let $\Gamma$ be a connected graph such that $\Aut(\Gamma)$ has at most two orbits on $\E(\Gamma)$. Then $\lambda(\Gamma) = \delta(\Gamma)$.
\end{theorem}

Note that, in contrast with the above-mentioned results on graphs with two vertex orbits, no assumption on the girth is needed in Theorem~\ref{thm:edge}, and the graph need not be regular.

For vertex-connectivity, the situation is different. For $c \ge 2$ and $m \ge 2$, the {\em windmill} obtained from $c$ copies of $\K_m$ by adding a new vertex adjacent to all the other vertices has exactly two edge orbits and minimum valency $m$, but its vertex-connectivity is $1$. As we show, regularity is the key assumption that prevents such behaviour. For an integer $d \ge 2$, let $p(d)$ denote the smallest prime divisor of $d$. Our main result on vertex-connectivity is the following.

\begin{theorem}\label{thm:vertex}
Let $\Gamma$ be a connected $d$-valent graph with $d \ge 2$, such that $\Aut(\Gamma)$ has at most two orbits on $\E(\Gamma)$. If $\kappa(\Gamma) < d$, then $\Aut(\Gamma)$ has exactly two orbits on $\E(\Gamma)$ and one of the following holds:
\begin{itemize}
\item[(i)] $\Gamma$ is not vertex-transitive and $\kappa(\Gamma) \ge p(d)$;
\item[(ii)] $\Gamma$ is vertex-transitive and $\kappa(\Gamma) \ge \Mbound{d}$.
\end{itemize}
\end{theorem}

Let us comment on the relation of Theorem~\ref{thm:vertex} to the results mentioned above. The claim that $\Aut(\Gamma)$ has exactly two orbits on $\E(\Gamma)$ is the theorem of Watkins and Mader on edge-transitive graphs, and the bound in part~(ii) is Mader's bound (\ref{eq:Mader}), which holds for all connected vertex-transitive graphs of valency $d \ne 3$ (for $d = 3$, Watkins' bound shows that a connected vertex-transitive graph satisfies $\kappa(\Gamma) = 3$). 
Therefore, in order to prove Theorem~\ref{thm:vertex}, we may assume that $\Gamma$ is not vertex-transitive and prove that then 
$\kappa(\Gamma) \ge p(d)$.

In Section~\ref{sec:shapes} we observe that a connected graph with exactly two edge orbits has one of four possible ``shapes'', denoted by (V), (L), (B) and (P), according to how its edge orbits join its vertex orbits. The graphs of shape (V) are the vertex-transitive ones. A graph of shape (B) is bipartite and its automorphism group is transitive on each of the two sets of the bipartition, and so it satisfies $\kappa(\Gamma) = \delta(\Gamma)$ by the above-mentioned theorem of Liang and Meng. In the proof of Theorem~\ref{thm:vertex}, we could therefore additionally assume that the graph has shape (L) or (P); however, we choose not to rely on the theorem of Liang and Meng and treat
 all four shapes simultaneously.

Since $p(d) \le d/2 < 2(d+1)/3 \le \Mbound{d}$ if $d$ is not a prime, and since part~(i) of Theorem~\ref{thm:vertex} cannot hold if $d$ is a prime, Theorem~\ref{thm:vertex} has the following immediate consequence (note that $\Wbound{d} = \Mbound{d}$ for every prime $d \ne 3$).

\begin{corollary}\label{cor:vertex}
Let $\Gamma$ be a connected $d$-valent graph with $d \ge 2$, such that $\Aut(\Gamma)$ has at most two orbits on $\E(\Gamma)$. If $d$ is not a prime, then $\kappa(\Gamma) \ge p(d)$. If $d$ is a prime, then $\kappa(\Gamma) \ge \Wbound{d}$, and $\kappa(\Gamma) = d$ unless $\Gamma$ is vertex-transitive.
\end{corollary}

The bounds in Theorem~\ref{thm:vertex} and Corollary~\ref{cor:vertex} are sharp in the following sense.

\begin{theorem}\label{thm:sharp}
Let $d \ge 4$ be an integer.
\begin{itemize}
\item[(i)] If $q$ is a divisor of $d$ with $2 \le q < d$, then there exists a connected $d$-valent graph with exactly two edge orbits that is not vertex-transitive and has vertex-connectivity $q$.
\item[(ii)] If $d \equiv 2 \pmod{3}$, then there exists a connected $d$-valent vertex-transitive graph with exactly two edge orbits and with vertex-connectivity $2(d+1)/3$.
\end{itemize}
\end{theorem}

Theorem~\ref{thm:sharp} shows that the bound in Corollary~\ref{cor:vertex} is attained for every $d$ that is not a prime, and since $d \equiv 5 \pmod{6}$ implies $d \equiv 2 \pmod{3}$ and thus $\Wbound{d} = 2(d+1)/3$, the bound is also attained for every prime $d \equiv 5 \pmod{6}$.
For primes $d \equiv 1 \pmod 6$, the situation is different. For $d = 7$, the bound in Corollary~\ref{cor:vertex} equals $6$ and is attained (see Section~\ref{sec:lex}). For larger primes $d \equiv 1 \pmod 6$, the bound equals $(2d+4)/3$, and it is not attained. In fact, we prove the following.

\begin{theorem}\label{thm:onemodsix}
Let $d \ge 13$ be an integer with $d \equiv 1 \pmod 6$, and let $\Gamma$ be a connected $d$-valent vertex-transitive graph such that $\Aut(\Gamma)$ has at most two orbits on $\E(\Gamma)$. Then $\kappa(\Gamma) \ge (2d+7)/3$.
\end{theorem}

By Corollary~\ref{cor:vertex}, a connected graph of prime valency $d$ with at most two edge orbits and with vertex-connectivity smaller than $d$ is vertex-transitive. Since $\Wbound{d} = (2d+4)/3$ for $d \equiv 1 \pmod 3$, Theorem~\ref{thm:onemodsix} thus has the following consequence.

\begin{corollary}\label{cor:primes}
Let $d \ge 13$ be a prime with $d \equiv 1 \pmod 6$, and let $\Gamma$ be a connected $d$-valent graph such that $\Aut(\Gamma)$ has at most two orbits on $\E(\Gamma)$. Then $\kappa(\Gamma) \ge (2d+7)/3$. In particular, the bound in Corollary~\ref{cor:vertex} is not attained for such $d$.
\end{corollary}

Recall that Mader's bound (\ref{eq:Mader}), which equals $(2d+4)/3$ for $d \equiv 1 \pmod 3$, is attained by vertex-transitive graphs of every valency $d \neq 3$. Theorem~\ref{thm:onemodsix} thus shows that the assumption on the number of edge orbits does have an effect on the vertex-connectivity even in the class of vertex-transitive graphs. For primes $d \equiv 1 \pmod 6$ with $d \ge 13$, we do not know the smallest vertex-connectivity of a connected $d$-valent graph with at most two edge orbits; we discuss this in Section~\ref{sec:final}.

Finally, the bound on the number of edge orbits in Theorems~\ref{thm:edge} and~\ref{thm:vertex} cannot be relaxed. In Section~\ref{sec:necklaces} we show that the $d$-valent graphs with edge-connectivity $2$ belonging to a family that goes back to Chartrand~\cite{Chartrand} and to Liu and Meng~\cite{LiuMeng2008} have exactly three edge orbits.

The paper is organised as follows. In Section~\ref{sec:shapes} we describe the possible quotients of graphs with two edge orbits by their automorphism groups. In Section~\ref{sec:edge} we prove Theorem~\ref{thm:edge} and Corollary~\ref{cor:2conn}, using the method of atoms of Mader and Watkins. In Section~\ref{sec:VC} we recall the analogous theory of atoms for vertex-connectivity and use it to prove Theorems~\ref{thm:vertex} and~\ref{thm:onemodsix}. In all these proofs, the key observation is the one used by Watkins in the proof of~\cite[Corollary~1A]{Watkins} and by Mader in the proof of~\cite[Satz~2]{MaderArch}, namely that no automorphism maps an edge inside an atom to an edge leaving an atom. Atoms have also proved useful in the study of cyclic edge-connectivity of cubic graphs (see~\cite{NedelaSkoviera1995}). Note that Theorem~\ref{thm:edge} is used in the proof of Theorem~\ref{thm:vertex}. In Section~\ref{sec:examples} we present the examples and prove Theorem~\ref{thm:sharp}, and in Section~\ref{sec:final} we discuss some open questions.

\section{The quotient of a graph with two edge orbits}\label{sec:shapes}

The structure of a graph with two edge orbits is conveniently described by the quotient of the graph by its automorphism group. Such a quotient is in general not a simple graph, but rather a graph in the sense of~\cite{MalnicNedelaSkoviera2000}, which allows parallel edges, loops and semi-edges.
To be more precise, let $\Gamma$ be a graph and let $G \le \Aut(\Gamma)$. The {\em quotient} $\Gamma/G$ is the graph whose vertices and edges are the $G$-orbits on $\V(\Gamma)$ and $\E(\Gamma)$, respectively. An edge orbit $e^G$ joining two distinct vertex orbits $u^G$ and $v^G$ yields an edge between the vertices $u^G$ and $v^G$ of $\Gamma/G$. An edge orbit $e^G$ whose edges have both end-vertices in a single vertex orbit $u^G$ yields a semi-edge at $u^G$ if some element of $G$ reverses the edge $e$, and a loop at $u^G$ otherwise.
The proof of the following lemma is straightforward and is omitted.

\begin{figure}[ht]
\begin{center}
\begin{tikzpicture}[
    O1/.style={circle, draw, fill=black, inner sep=3pt},
    O2/.style={circle, draw, fill=white, inner sep=3pt},
    O3/.style={circle, draw, fill=black!35, inner sep=3pt},
    e1/.style={semithick},
    e2/.style={semithick, dashed},
    lab/.style={font=\small}]
\begin{scope}[shift={(0,0)}]
  \node[O1] (a) at (0,0) {};
  \draw[e1] (a) -- (-0.75,0);
  \draw[e2] (a) -- (0.75,0);
  \node[lab] at (0,-0.9) {(V$_1$)};
\end{scope}
\begin{scope}[shift={(2.2,0)}]
  \node[O1] (a) at (0,0) {};
  \draw[e1] (a) -- (-0.75,0);
  \draw[e2] (a) to[out=30, in=-30, looseness=14] (a);
  \node[lab] at (0,-0.9) {(V$_2$)};
\end{scope}
\begin{scope}[shift={(4.6,0)}]
  \node[O1] (a) at (0,0) {};
  \draw[e1] (a) to[out=150, in=210, looseness=14] (a);
  \draw[e2] (a) to[out=30, in=-30, looseness=14] (a);
  \node[lab] at (0,-0.9) {(V$_3$)};
\end{scope}
\begin{scope}[shift={(7.0,0)}]
  \node[O1] (a) at (-0.5,0) {};
  \node[O2] (b) at (0.5,0) {};
  \draw[e1] (a) -- (-1.25,0);
  \draw[e2] (a) -- (b);
  \node[lab] at (0,-0.9) {(L$_1$)};
\end{scope}
\begin{scope}[shift={(9.6,0)}]
  \node[O1] (a) at (-0.5,0) {};
  \node[O2] (b) at (0.5,0) {};
  \draw[e1] (a) to[out=150, in=210, looseness=14] (a);
  \draw[e2] (a) -- (b);
  \node[lab] at (0,-0.9) {(L$_2$)};
\end{scope}
\begin{scope}[shift={(11.7,0)}]
  \node[O1] (a) at (-0.5,0) {};
  \node[O2] (b) at (0.5,0) {};
  \draw[e1] (a) to[bend left=35] (b);
  \draw[e2] (a) to[bend right=35] (b);
  \node[lab] at (0,-0.9) {(B)};
\end{scope}
\begin{scope}[shift={(14.0,0)}]
  \node[O1] (a) at (-0.8,0) {};
  \node[O2] (b) at (0,0) {};
  \node[O3] (c) at (0.8,0) {};
  \draw[e1] (a) -- (b);
  \draw[e2] (b) -- (c);
  \node[lab] at (0,-0.9) {(P)};
\end{scope}
\end{tikzpicture}
\caption{\small{The seven possible quotients $\Gamma/\Aut(\Gamma)$ of a connected graph $\Gamma$ with exactly two edge orbits $E_1$ (solid) and $E_2$ (dashed). A semi-edge is drawn as a line with only one end-vertex. The vertex orbits $O_1$, $O_2$ and $O_3$ are drawn in black, white and grey, respectively.}}
\label{fig:quotients}
\end{center}
\end{figure}
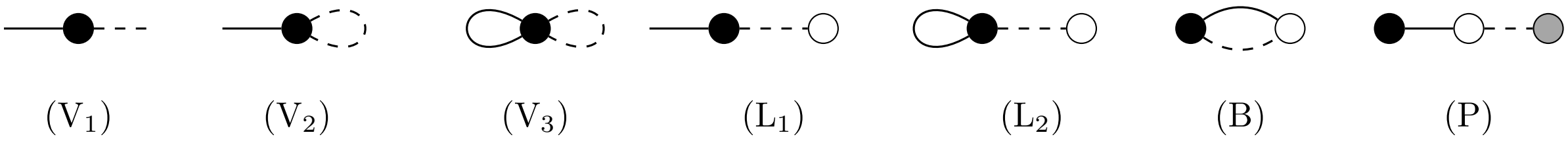

\begin{lemma}\label{lem:shapes}
Let $\Gamma$ be a connected graph such that $G = \Aut(\Gamma)$ has exactly two orbits $E_1$ and $E_2$ on $\E(\Gamma)$. Then $\Gamma/G$ is isomorphic to exactly one of the seven graphs shown in Figure~\ref{fig:quotients}. More precisely, up to renaming the edge orbits, exactly one of the following holds:
\begin{itemize}
\item[(V)] $G$ is transitive on $\V(\Gamma)$, and each of the two edges of $\Gamma/G$ is a semi-edge or a loop;
\item[(L)] $G$ has two orbits $O_1$ and $O_2$ on $\V(\Gamma)$, the edges in $E_1$ have both end-vertices in $O_1$, and the edges in $E_2$ join $O_1$ to $O_2$; that is, $\Gamma/G$ consists of an edge joining $O_1$ and $O_2$ and of a semi-edge or a loop at $O_1$;
\item[(B)] $G$ has two orbits $O_1$ and $O_2$ on $\V(\Gamma)$, and the edges in $E_1$ as well as the edges in $E_2$ join $O_1$ to $O_2$; that is, $\Gamma/G$ consists of two parallel edges joining $O_1$ and $O_2$;
\item[(P)] $G$ has three orbits $O_1$, $O_2$ and $O_3$ on $\V(\Gamma)$, the edges in $E_1$ join $O_1$ to $O_2$, and the edges in $E_2$ join $O_2$ to $O_3$; that is, $\Gamma/G$ consists of an edge joining $O_1$ and $O_2$ and an edge joining $O_2$ and $O_3$.
\end{itemize}
In cases (V) and (B), every vertex of $\Gamma$ is incident with edges from both $E_1$ and $E_2$. In cases (L) and (P), there is a $G$-orbit on $\V(\Gamma)$ whose vertices are incident only with edges from one edge orbit.
\end{lemma}

We say that a connected graph $\Gamma$ with exactly two edge orbits has {\em shape} (V), (L), (B) or (P) if the corresponding case of Lemma~\ref{lem:shapes} holds. The shape thus determines the quotient $\Gamma/\Aut(\Gamma)$ up to replacing loops by semi-edges, and it is all we shall need in the rest of the paper. The three quotients of shape (V) are denoted by (V$_1$), (V$_2$) and (V$_3$), and the two quotients of shape (L) by (L$_1$) and (L$_2$), as in Figure~\ref{fig:quotients}. Note that a vertex-transitive graph with exactly two edge orbits has quotient (V$_1$), (V$_2$) or (V$_3$) if and only if its automorphism group has exactly two, three or four orbits on the arcs, respectively (for the orbits of the automorphism group of a vertex-transitive graph on its arcs, see~\cite{ConderPisanskiZitnik2017}).

\section{Edge-connectivity}\label{sec:edge}

Let $\Gamma$ be a connected graph and let $\lambda = \lambda(\Gamma)$. A non-empty proper subset $S$ of $\V(\Gamma)$ with $|\partial S| = \lambda$ is called a {\em $\lambda$-fragment} of $\Gamma$, and a $\lambda$-fragment of the smallest possible size is called a {\em $\lambda$-atom} of $\Gamma$. Since $\partial S = \partial(\V(\Gamma) \setminus S)$, the complement of a $\lambda$-fragment is again a $\lambda$-fragment, and hence every $\lambda$-atom has at most $|\V(\Gamma)|/2$ vertices. For $X, Y \subseteq \V(\Gamma)$, let $e(X,Y)$ denote the number of edges with one end-vertex in $X$ and the other in $Y$. We will need the following identity, which is folklore; we provide its proof for the sake of completeness.

\begin{lemma}\label{lem:sub}
Let $\Gamma$ be a graph and let $X, Y \subseteq \V(\Gamma)$. Then
\begin{equation}\label{eq:sub}
|\partial X| + |\partial Y| = |\partial(X\cap Y)| + |\partial(X \cup Y)| + 2e(X\setminus Y, Y\setminus X).
\end{equation}
\end{lemma}

\begin{proof}
Consider the partition of $\V(\Gamma)$ into the sets $X\cap Y$, $X\setminus Y$, $Y \setminus X$ and $\V(\Gamma) \setminus (X \cup Y)$, and let $f$ be an edge of $\Gamma$. If both end-vertices of $f$ lie in the same set of this partition, then $f$ belongs to none of the sets $\partial X$, $\partial Y$, $\partial(X\cap Y)$ and $\partial(X\cup Y)$. If $f$ joins a vertex of $X\setminus Y$ to a vertex of $Y\setminus X$, then $f$ belongs to $\partial X$ and $\partial Y$ but to neither of $\partial(X\cap Y)$ and $\partial(X\cup Y)$, and it is counted twice in the term $2e(X\setminus Y, Y\setminus X)$. In each of the remaining five cases, a direct inspection shows that $f$ belongs to as many of the sets $\partial X$ and $\partial Y$ as of the sets $\partial(X\cap Y)$ and $\partial(X\cup Y)$ (namely to two of each if $f$ joins $X\cap Y$ to $\V(\Gamma)\setminus(X\cup Y)$, and to one of each otherwise). Hence every edge contributes equally to both sides of (\ref{eq:sub}).
\end{proof}

The following lemma is implicit in the proof of a theorem of Chartrand~\cite[Theorem~1$'$]{Chartrand} stating that $\lambda(\Gamma) = \delta(\Gamma)$ whenever $\delta(\Gamma) \ge \lfloor |\V(\Gamma)|/2 \rfloor$. We include a short proof.

\begin{lemma}\label{lem:large}
Let $\Gamma$ be a connected graph with $\lambda(\Gamma) < \delta(\Gamma)$. Then every $\lambda$-fragment of $\Gamma$ has at least $\delta(\Gamma)+1$ vertices. In particular, $|\V(\Gamma)| \ge 2\delta(\Gamma) + 2$.
\end{lemma}

\begin{proof}
Let $\delta = \delta(\Gamma)$ and let $S$ be a non-empty set of $s \le \delta$ vertices. Every vertex of $S$ has at most $s-1$ neighbours in $S$, and thus at least $\delta - s + 1$ neighbours outside $S$. Hence
$$
|\partial S| \ge s(\delta - s + 1) = \delta + (s-1)(\delta - s) \ge \delta > \lambda(\Gamma),
$$
and so $S$ is not a $\lambda$-fragment. Therefore, every $\lambda$-fragment has more than $\delta$ vertices. The second part of the lemma follows from the first, since the complement of a $\lambda$-fragment is a $\lambda$-fragment.
\end{proof}

The following lemma is essentially contained in~\cite[p.~28]{Mader} (see also~\cite[Lemma~2.1 and Theorem~1]{Watkins} for the analogous facts about vertex-connectivity). Mader defines atoms as the fragments that are minimal with respect to inclusion and obtains their disjointness by referring to the proof of~\cite[Satz~4]{Mader}. For the sake of completeness, we give an independent proof for our definition.

\begin{lemma}\label{lem:atoms}
Let $\Gamma$ be a connected graph with $\lambda(\Gamma) < \delta(\Gamma)$. Then the $\lambda$-atoms of $\Gamma$ are pairwise disjoint, and every $\lambda$-atom induces a connected subgraph of $\Gamma$. Moreover, $\Aut(\Gamma)$ permutes the $\lambda$-atoms of $\Gamma$.
\end{lemma}

\begin{proof}
Let $\lambda = \lambda(\Gamma)$, and let $A$ and $B$ be distinct $\lambda$-atoms with $A\cap B \neq \emptyset$. Since $\lambda$-atoms have at most $|\V(\Gamma)|/2$ vertices, we have $|A \cup B| \le |A| + |B| - 1 < |\V(\Gamma)|$. Hence $A\cap B$ and $A\cup B$ are non-empty proper subsets of $\V(\Gamma)$, and Lemma~\ref{lem:sub} implies that $|\partial(A\cap B)| + |\partial(A\cup B)| \le 2\lambda$. Since each of the two summands is at least $\lambda$, it follows that $|\partial(A\cap B)| = |\partial(A\cup B)| = \lambda$ and thus $A\cap B$ is a $\lambda$-fragment. Moreover, since $|A| = |B|$ and $A \neq B$, we have $|A\cap B| < |A|$, contradicting the minimality of $|A|$. This contradiction shows that distinct $\lambda$-atoms are disjoint.

If the subgraph induced by a $\lambda$-atom $A$ were disconnected, then $A = A_1 \cup A_2$ for some non-empty disjoint sets $A_1$ and $A_2$ with no edges between them. Then $\partial A$ is the disjoint union of $\partial A_1$ and $\partial A_2$, and since $\Gamma$ is connected, both of these sets are non-empty. Hence $|\partial A_1| < \lambda$, contradicting the definition of $\lambda$. Finally, an automorphism of $\Gamma$ clearly maps $\lambda$-fragments to $\lambda$-fragments of the same size, and thus $\lambda$-atoms to $\lambda$-atoms.
\end{proof}

\begin{proof}[Proof of Theorem~\ref{thm:edge}]
Suppose, on the contrary, that $\lambda = \lambda(\Gamma) < \delta(\Gamma)$, and let $G = \Aut(\Gamma)$. 
By Lemma~\ref{lem:atoms}, the $\lambda$-atoms are pairwise disjoint.
Call an edge of $\Gamma$ {\em internal} if both of its end-vertices lie in the same $\lambda$-atom, and call a vertex $v$ a {\em port} if $v$ lies in some $\lambda$-atom $A$ and has a neighbour outside $A$.  Since the set of atoms is preserved by the action of $G$, so are the set of internal edges and the set of ports.

Let $A$ be a $\lambda$-atom and let $P$ be the set of ports in $A$. Since every port in $P$ is incident with at least one edge of $\partial A$, we have
\begin{equation}\label{eq:P}
|P| \le |\partial A| = \lambda.
\end{equation}
By Lemmas~\ref{lem:large} and~\ref{lem:atoms}, $A$ induces a connected subgraph with at least two vertices, and so every vertex of $A$ is incident with an internal edge. On the other hand, $\partial A$ is non-empty since $\Gamma$ is connected, and no edge of $\partial A$ is internal since the $\lambda$-atoms are pairwise disjoint. Hence both the set of internal edges and its complement in $\E(\Gamma)$ are non-empty.
Since they are preserved by the action of $G$, it follows that they are precisely the two orbits of $G$ on $\E(\Gamma)$. In particular, $G$ acts transitively on the set of internal edges.
Since $G$ maps ports to ports, every internal edge thus has the same number $\ell \in \{0,1,2\}$ of end-vertices that are ports. 
Since every vertex of $P$ is incident with an internal edge, we see that $\ell \ge 1$.

Suppose that $\ell = 1$. Since $A$ contains an internal edge and exactly one of its end-vertices is a port, $A$ contains a vertex $v$ that is not a port. All neighbours of $v$ lie in $A$, and since every edge at $v$ is internal and has exactly one end-vertex in $P$, all neighbours of $v$ lie in $P$. Hence $\delta(\Gamma) \le \val(v) \le |P| \le \lambda$ by (\ref{eq:P}), which contradicts our assumption.

We may thus assume that $\ell = 2$. Since every vertex of $A$ is incident with an internal edge, every vertex of $A$ is then a port, that is, $P = A$. By (\ref{eq:P}) and Lemma~\ref{lem:large}, we then have $\delta(\Gamma) + 1 \le |A| = |P| \le \lambda$, which is again a contradiction. This completes the proof.
\end{proof}

Theorem~\ref{thm:edge} has the following immediate consequence for vertex-connectivity of graphs with at most two edge orbits.

\begin{corollary}\label{cor:2conn}
Let $\Gamma$ be a connected regular graph of valency at least $2$ such that $\Aut(\Gamma)$ has at most two orbits on $\E(\Gamma)$. Then $\kappa(\Gamma) \ge 2$. In particular, $\Gamma$ has no cut vertex.
\end{corollary}

\begin{proof}
Let $d \ge 2$ be the valency of $\Gamma$. If $\Gamma$ is complete, then $\kappa(\Gamma) = d \ge 2$. Otherwise, let $S$ be a set of $\kappa(\Gamma)$ vertices such that $\Gamma - S$ is disconnected, and let $C_1, \ldots, C_r$, $r \ge 2$, be the vertex sets of the connected components of $\Gamma - S$. Every edge of $\partial C_i$ joins $C_i$ to $S$, and so the sets $\partial C_1, \ldots, \partial C_r$ are pairwise disjoint sets of edges incident with vertices of $S$. By Theorem~\ref{thm:edge}, we have $|\partial C_i| \ge \lambda(\Gamma) = d$ for every $i$, and hence
$$
rd \le \sum_{i=1}^r |\partial C_i| \le |S|\, d.
$$
Therefore $\kappa(\Gamma) = |S| \ge r \ge 2$.
\end{proof}

\begin{remark}\label{rem:tough}
The above proof also shows that if $\Gamma$ is a connected $d$-valent graph with $\lambda(\Gamma) = d$ and $S$ is a set of vertices such that $\Gamma - S$ is disconnected, then $\Gamma - S$ has at most $|S|$ connected components (in other words, $\Gamma$ is $1$-tough in the sense of Chv\'atal~\cite{Chvatal1973}), which was already proved by Cioab\u{a} and Gu~\cite[Theorem~1.12]{CioabaGu2016}. 
\end{remark}

\section{Vertex-connectivity}
\label{sec:VC}

We now turn to vertex-connectivity. In Section~\ref{sec:katoms} we recall the theory of atoms for vertex-connectivity, due to Watkins~\cite{Watkins} and Mader~\cite{MaderArch,MaderAtoms1971}. In Section~\ref{sec:vertexproof} we use it to prove Theorem~\ref{thm:vertex}, and in Section~\ref{sec:onemodsix} we prove Theorem~\ref{thm:onemodsix}.

\subsection{Atoms}\label{sec:katoms}

Let $\Gamma$ be a connected graph that is not complete, and let $\kappa = \kappa(\Gamma)$. For $X \subseteq \V(\Gamma)$, let $N(X)$ denote the set of vertices outside $X$ that have a neighbour in $X$, and let $X^* = \V(\Gamma) \setminus (X \cup N(X))$. If $X$ and $X^*$ are both non-empty, then $N(X)$ separates $X$ from $X^*$, and so $|N(X)| \ge \kappa$. A set $F \subseteq \V(\Gamma)$ such that $F$ and $F^*$ are non-empty and $|N(F)| = \kappa$ is called a {\em $\kappa$-fragment} of $\Gamma$, and a $\kappa$-fragment of the smallest possible size is called a {\em $\kappa$-atom} of $\Gamma$. (The $\kappa$-atoms are precisely the vertex sets of the {\em atomic parts} of Watkins~\cite{Watkins}.)

\begin{lemma}\label{lem:Fbar}
Let $F$ be a $\kappa$-fragment of $\Gamma$. Then $F^*$ is a $\kappa$-fragment and $N(F^*) = N(F)$. In particular, every vertex of $N(F)$ has a neighbour in $F$ and a neighbour in $F^*$, and every $\kappa$-atom has at most $|F^*|$ vertices.
\end{lemma}

\begin{proof}
Since there are no edges between $F$ and $F^*$, every vertex outside $F^*$ that has a neighbour in $F^*$ lies in $N(F)$, and so $N(F^*) \subseteq N(F)$. On the other hand, $F^*$ is non-empty and the complement of $F^* \cup N(F^*)$ contains $F \ne \emptyset$, and so $|N(F^*)| \ge \kappa = |N(F)|$. Hence $N(F^*) = N(F)$ and $F^*$ is a $\kappa$-fragment. The remaining claims follow immediately.
\end{proof}

The following inequality is well known (see, for example,~\cite[Proposition~2.2]{JacksonJordan2005}); we include its short proof for the sake of completeness.

\begin{lemma}\label{lem:vsub}
For all $X, Y \subseteq \V(\Gamma)$, we have $|N(X \cap Y)| + |N(X \cup Y)| \le |N(X)| + |N(Y)|$.
\end{lemma}

\begin{proof}
A vertex of $N(X\cup Y)$ lies outside $X \cup Y$ and has a neighbour in $X$ or in $Y$, and so $N(X \cup Y) \subseteq (N(X)\setminus Y) \cup (N(Y) \setminus X)$. Since $N(X)$ is disjoint from $X$ and $N(Y)$ is disjoint from $Y$, the intersection of the sets $N(X)\setminus Y$ and $N(Y)\setminus X$ equals $N(X) \cap N(Y)$, and so
$$
|N(X\cup Y)| \le |N(X)\setminus Y| + |N(Y)\setminus X| - |N(X) \cap N(Y)|.
$$
A vertex of $N(X \cap Y)$ lies outside $X \cap Y$, but in $X \cup N(X)$ and in $Y \cup N(Y)$, and hence in one of the sets $N(X)\cap N(Y)$, $N(X) \cap Y$ and $X \cap N(Y)$. Therefore
$$
|N(X\cap Y)| \le |N(X) \cap N(Y)| + |N(X)\cap Y| + |N(Y) \cap X|.
$$
Adding the two inequalities gives the result.
\end{proof}

The following lemma and its corollary are due to Watkins~\cite[Theorem~1 and Lemma~3.5]{Watkins} and Mader~\cite[Satz~1 and Korollar~1]{MaderAtoms1971} (see also~\cite[Lemma~1]{MaderArch}). In fact, Mader proved that if a $\kappa$-atom $B$ intersects a set $T$ of $\kappa$ vertices such that $\Gamma - T$ is disconnected, then $B \subseteq T$ and $|B| \le \kappa/2$. For the sake of completeness, we give short proofs of the facts that we need, based on Lemma~\ref{lem:vsub}.

\begin{lemma}\label{lem:atomfrag}
Let $A$ be a $\kappa$-atom and $F$ a $\kappa$-fragment of $\Gamma$. If $A \cap F \ne \emptyset$, then $A \subseteq F$.
\end{lemma}

\begin{proof}
Clearly,
no vertex of $F^*$ lies in $A\cap F$ or is adjacent to a vertex of $A \cap F$. Since $F^*$ is non-empty, it follows that
\begin{equation}\label{eq:AcapF}
|N(A\cap F)| \ge \kappa.
\end{equation}

Suppose that $A^* \cap F^* = \emptyset$, that is, $F^* \subseteq A \cup N(A)$. Every vertex of $F^*\setminus A$ then lies in $N(A)$ and outside $A \cup F$, and thus in $N(A \cup F)$. Similarly, every vertex of $N(F) \setminus A$ lies in $N(A\cup F)$. Since $F^*$ and $N(F)$ are disjoint, and since $A$ is the disjoint union of the sets $A\cap F$, $A \cap N(F)$ and $A \cap F^*$, we obtain
$$
|N(A\cup F)| \ge |F^*\setminus A| + |N(F) \setminus A| = |F^*| + \kappa - |A| + |A \cap F| \ge \kappa + |A\cap F|,
$$
where the last inequality follows from Lemma~\ref{lem:Fbar}. By Lemma~\ref{lem:vsub}, we then have $|N(A \cap F)| \le 2\kappa - |N(A\cup F)| \le \kappa - |A\cap F| < \kappa$, contradicting (\ref{eq:AcapF}).

The above contradiction shows that $A^* \cap F^* \ne \emptyset$. A vertex of $A^* \cap F^*$ lies outside $A \cup F$ and has no neighbour in $A \cup F$, and so $|N(A \cup F)| \ge \kappa$. By Lemma~\ref{lem:vsub}, we then have $|N(A\cap F)| \le |N(A)| + |N(F)| - |N(A\cup F)| \le \kappa$. Using (\ref{eq:AcapF}), we see that $|N(A\cap F)| = \kappa$, and thus $A\cap F$ is a $\kappa$-fragment. The minimality of $|A|$ implies that $A \cap F = A$, and therefore $A \subseteq F$, as claimed.
\end{proof}

\begin{corollary}\label{cor:katoms}
Let $\Gamma$ be a connected graph that is not complete. Then the following hold.
\begin{itemize}
\item[(a)] Distinct $\kappa$-atoms of $\Gamma$ are disjoint.
\item[(b)] Every $\kappa$-atom of $\Gamma$ induces a connected subgraph of $\Gamma$.
\item[(c)] $\Aut(\Gamma)$ permutes the $\kappa$-atoms of $\Gamma$.
\item[(d)] If $F$ is a $\kappa$-fragment and $B$ is a $\kappa$-atom such that $B \cap F = \emptyset$ and $B \cap N(F) \ne \emptyset$, then $B \subseteq N(F)$.
\end{itemize}
\end{corollary}

\begin{proof}
Part (a) follows from Lemma~\ref{lem:atomfrag}, since $\kappa$-atoms are $\kappa$-fragments of equal size. If a $\kappa$-atom $A$ were the union of non-empty sets $A_1$ and $A_2$ with no edges between them, then $N(A_1) \subseteq N(A)$ and $A_1^* \supseteq A^* \ne \emptyset$, and so $A_1$ would be a smaller $\kappa$-fragment; this proves (b). 
Clearly, an automorphism of $\Gamma$ sends a $\kappa$-fragment to a $\kappa$-fragment, proving
part (c). To prove (d), note that $B \subseteq N(F) \cup F^*$. If $B$ had a vertex in $F^*$, then $B \subseteq F^*$ by Lemmas~\ref{lem:Fbar} and~\ref{lem:atomfrag}, contradicting $B \cap N(F) \ne \emptyset$.
\end{proof}

\subsection{Proof of Theorem~\ref{thm:vertex}}\label{sec:vertexproof}

If $\Gamma$ is vertex-transitive, then Theorem~\ref{thm:vertex} follows from known results. Indeed, if $\kappa(\Gamma) < d$, then $\Aut(\Gamma)$ is not transitive on $\E(\Gamma)$ by the theorem of Watkins and Mader, and so it has exactly two orbits on $\E(\Gamma)$. Moreover, if $d \ne 3$, then $\kappa(\Gamma) \ge \Mbound{d}$ is Mader's bound (\ref{eq:Mader}), while if $d = 3$, then Watkins' bound gives $\kappa(\Gamma) \ge 2(d+1)/3 > 2$, contradicting $\kappa(\Gamma) < d$. The main content of Theorem~\ref{thm:vertex} is thus that $\kappa(\Gamma) \ge p(d)$ for graphs that are not vertex-transitive. We do not exclude vertex-transitive graphs in the proof below, however, since Claims~\ref{cl:caseI} and~\ref{cl:caseII} are also needed for vertex-transitive graphs in the proof of Theorem~\ref{thm:onemodsix}.

The proof proceeds as follows. We first show that $\Aut(\Gamma)$ has exactly two orbits on $\E(\Gamma)$, one of which consists of the edges with both end-vertices in the same $\kappa$-atom (Claim~\ref{cl:split}). We then distinguish two cases, according to whether the edges of the other orbit have one or both of their end-vertices in $\kappa$-atoms. In the first case, $\Gamma$ is not vertex-transitive and $\kappa(\Gamma) \ge p(d)$ (Claim~\ref{cl:caseI}), and in the second case, $\Gamma$ is vertex-transitive (Claim~\ref{cl:caseII}). The proofs of parts (i) and (ii) of Claim~\ref{cl:caseII} follow the arguments of Watkins~\cite[Lemma~4.1 and Theorem~3]{Watkins} and Mader~\cite[Lemma~4 and Satz~3]{MaderArch} for vertex-transitive graphs. There, vertex-transitivity is assumed, whereas here the $\kappa$-atoms partition the vertex set in Case II, as a consequence of the assumption on the edge orbits, and vertex-transitivity is derived rather than assumed.

\begin{proof}[Proof of Theorem~\ref{thm:vertex}]
Let $\Gamma$ be a connected $d$-valent graph with $d \ge 2$ such that $G = \Aut(\Gamma)$ has at most two orbits on $\E(\Gamma)$, let $\kappa = \kappa(\Gamma)$, and suppose that $\kappa < d$. In particular, $\Gamma$ is not complete. Let $A$ be a $\kappa$-atom of $\Gamma$ and let $a = |A|$. Recall that $|N(A)| = \kappa$. Every vertex of $A$ has all its neighbours in $A \cup N(A)$, and hence
\begin{equation}\label{eq:a}
d \le (a-1) + \kappa.
\end{equation}
Since $\kappa < d$, this implies that $a \ge 2$. By Corollary~\ref{cor:katoms}(b), the subgraph induced by $A$ is connected, and so it has at least one edge.

\begin{claim}\label{cl:split}
The group $G$ has exactly two orbits $E_1$ and $E_2$ on $\E(\Gamma)$, and they can be indexed in such a way that the following hold:
\begin{itemize}
\item[(i)] $\partial A \subseteq E_1$, and no edge of $E_1$ has both end-vertices in the same $\kappa$-atom;
\item[(ii)] every edge of $E_2$ has both end-vertices in the same $\kappa$-atom;
\item[(iii)] every edge of $E_1$ has at least one end-vertex in a $\kappa$-atom.
\end{itemize}
\end{claim}

To prove Claim~\ref{cl:split}, call an edge of $\Gamma$ {\em internal} if both of its end-vertices lie in the same $\kappa$-atom. By Corollary~\ref{cor:katoms}(a) and~(c), the $\kappa$-atoms are pairwise disjoint and permuted by $G$, and so the set of internal edges is $G$-invariant. This set is non-empty, since $A$ contains an edge, and its complement contains $\partial A$, which is non-empty since $\Gamma$ is connected and $A \ne \V(\Gamma)$. Hence $G$ has exactly two orbits on $\E(\Gamma)$, namely the set $E_2$ of internal edges and the set $E_1$ of the remaining edges, and (i) and (ii) hold. Finally, $E_1$ is the $G$-orbit of an edge of $\partial A$, which has an end-vertex in $A$, and since $G$ permutes the $\kappa$-atoms, (iii) holds. This proves Claim~\ref{cl:split}.

Let $U$ denote the union of all $\kappa$-atoms of $\Gamma$. Since $U$ is $G$-invariant and $E_1$ is a single $G$-orbit, Claim~\ref{cl:split}(iii) implies that exactly one of the following two cases occurs:
\begin{itemize}
\item[] {\sc Case I:} every edge of $E_1$ has exactly one end-vertex in $U$;
\item[] {\sc Case II:} every edge of $E_1$ has both end-vertices in $U$.
\end{itemize}

\begin{claim}\label{cl:caseI}
In Case I, the graph $\Gamma$ is not vertex-transitive and $\kappa \ge p(d)$.
\end{claim}

To prove Claim~\ref{cl:caseI}, suppose that we are in Case I, and let $W = \V(\Gamma) \setminus U$. Since $G$ permutes the $\kappa$-atoms of $\Gamma$, it preserves the set $U$ as well as $W$. Moreover, $A \subseteq U$ and $N(A) \subseteq W$, since every vertex of $N(A)$ is joined to a vertex of $A$ by an edge of $\partial A \subseteq E_1$ and we are in Case I.
In particular, $G$ has at least two orbits on $\V(\Gamma)$, and so $\Gamma$ is not vertex-transitive. By Claim~\ref{cl:split}(ii), no edge of $E_2$ is incident with a vertex of $W$. Since every vertex of $W$ is thus an end-vertex of some edge of $E_1$, and every edge of $E_1$ has exactly one end-vertex in $W$, $G$ acts transitively on $W$.

Let $w \in W$. All neighbours of $w$ lie in $U$, and if $\{w,x\}$ and $\{w,y\}$ are edges of $\Gamma$, then some $g \in G$ maps the first to the second, and since $g$ preserves $W$, it fixes $w$ and maps $x$ to $y$. Hence the stabiliser $G_w$ is transitive on the neighbours of $w$. Moreover, since $G$ permutes the $\kappa$-atoms, the intersections of the neighbourhood $N(w)$ with the
$\kappa$-atoms form a $G_w$-invariant partition of $N(w)$. In particular, since $G_w$ is transitive on $N(w)$, we have $d = tk$, where $k$ is the number of $\kappa$-atoms intersecting $N(w)$
and $t$ is the size of the intersection of $N(w)$ with a single such atom. Since $G$ is transitive on $W$,
$t$ and $k$ are independent of the choice of $w$.

By Lemma~\ref{lem:Fbar}, a vertex of $N(A) \subseteq W$ has a neighbour in $A$ as well as a neighbour in $A^*$, and the latter lies in a $\kappa$-atom different from $A$. Hence $k \ge 2$, and so $t \le d/p(d)$. Since every edge of $\partial A$ joins $A$ to $N(A)$, 
since every vertex of $N(A)$ has exactly $t$ neighbours in $A$, and since $|N(A)| = \kappa$, Theorem~\ref{thm:edge} implies that
$$
d = \lambda(\Gamma) \le |\partial A| = \kappa t \le \kappa\, \frac{d}{p(d)},
$$
and hence $\kappa \ge p(d)$. This proves Claim~\ref{cl:caseI}.

\begin{claim}\label{cl:caseII}
In Case II, the following hold:
\begin{itemize}
\item[(i)] the $\kappa$-atoms of $\Gamma$ form a partition of $\V(\Gamma)$, and $G$ acts transitively on the set of $\kappa$-atoms;
\item[(ii)] the set $N(A)$ is the union of $m$ $\kappa$-atoms for some $m \ge 2$, and hence $\kappa = ma$;
\item[(iii)] there is an integer $b$ such that $e(B,C) = b$ for every two distinct $\kappa$-atoms $B$ and $C$ that are joined by an edge, and $|\partial A| = mb$;
\item[(iv)] the graph $\Gamma$ is vertex-transitive.
\end{itemize}
\end{claim}

To prove Claim~\ref{cl:caseII}, suppose that we are in Case II. Then every edge of $E_1$ has both end-vertices in $U$, and by Claim~\ref{cl:split}(ii), so does every edge of $E_2$. Since every vertex of $\Gamma$ is incident with an edge, it follows that $U = \V(\Gamma)$, and so, by Corollary~\ref{cor:katoms}(a) and~(c), the $\kappa$-atoms form a $G$-invariant partition of $\V(\Gamma)$. By Claim~\ref{cl:split}, the edges of $E_2$ are thus precisely the edges with both end-vertices in the same $\kappa$-atom, and the edges of $E_1$ are those joining two distinct $\kappa$-atoms. Since every $\kappa$-atom has $a \ge 2$ vertices and induces a connected subgraph, it contains an edge of $E_2$. As $G$ is transitive on $E_2$ and permutes the $\kappa$-atoms, it is therefore transitive on the $\kappa$-atoms. This proves (i).

Every vertex of $N(A)$ lies in a $\kappa$-atom disjoint from $A$, which is contained in $N(A)$ by Corollary~\ref{cor:katoms}(d). Hence $N(A)$ is the union of some number $m \ge 1$ of $\kappa$-atoms, and $\kappa = ma$. Suppose that $m = 1$, that is, $N(A)$ is a single $\kappa$-atom $B$ and $\kappa = a$. By the same argument applied to $B$, the set $N(B)$ is a union of $\kappa$-atoms. By Lemma~\ref{lem:Fbar}, the vertices of $B$ have neighbours in $A$ as well as in $A^*$, and so $N(B)$ contains $A$ and a $\kappa$-atom different from $A$. Hence $\kappa = |N(B)| \ge 2a$, a contradiction. This proves (ii).

Since $E_1$ is a $G$-orbit and $G$ permutes the $\kappa$-atoms, the number $e(B,C)$ is the same, say $b$, for all pairs of distinct $\kappa$-atoms $B$ and $C$ joined by an edge. Every edge of $\partial A$ joins $A$ to one of the $m$ $\kappa$-atoms contained in $N(A)$, and each of these is joined to $A$ by an edge, since every vertex of $N(A)$ has a neighbour in $A$. Hence $|\partial A| = mb$, which proves (iii).

It remains to prove (iv). By (ii), we have $a \le \kappa/2 < d/2$. Hence every vertex has at most $a-1 < d/2$ neighbours in its own $\kappa$-atom, and thus more than $d/2$ neighbours outside it. In particular, every vertex is incident with an edge of $E_1$. Moreover, every vertex is incident with an edge of $E_2$, since its $\kappa$-atom induces a connected subgraph with at least two vertices. Let $\{u,v\} \in E_2$. Since $G$ is transitive on $E_2$, every vertex of $\Gamma$ lies in $u^G \cup v^G$. If $u^G = v^G$, then $G$ is transitive on $\V(\Gamma)$, as claimed. Suppose that $O_1 = u^G$ and $O_2 = v^G$ are distinct, so that every edge of $E_2$ joins $O_1$ to $O_2$. If the edges of $E_1$ had both end-vertices in the same $G$-orbit, the vertices of the other orbit would not be incident with an edge of $E_1$. Hence every edge of $E_1$ also joins $O_1$ to $O_2$, and so $\Gamma$ has shape (B). Since $A$ contains an edge of $E_2$, it contains a vertex $w_1 \in O_1$ and a vertex $w_2 \in O_2$. For $i \in \{1,2\}$, the more than $d/2$ neighbours of $w_i$ outside $A$ lie in $N(A) \setminus O_i$. Since $N(A) \setminus O_1$ and $N(A) \setminus O_2$ are disjoint, it follows that $\kappa = |N(A)| > d$, which is a contradiction. This proves Claim~\ref{cl:caseII}.

We can now complete the proof of Theorem~\ref{thm:vertex}. By Claim~\ref{cl:split}, $G$ has exactly two orbits on $\E(\Gamma)$. In Case I, part~(i) of the theorem holds by Claim~\ref{cl:caseI}. In Case II, $\Gamma$ is vertex-transitive by Claim~\ref{cl:caseII}(iv), and part~(ii) of the theorem holds, as explained at the beginning of this subsection.
\end{proof}

\begin{remark}\label{rem:watkins}
If $\Aut(\Gamma)$ is transitive on $\E(\Gamma)$, then Claim~\ref{cl:split} in the proof of Theorem~\ref{thm:vertex} shows that $\kappa = d$. This is the result of Watkins~\cite[Corollary~1A]{Watkins} and Mader~\cite[Satz~2]{MaderArch} for regular graphs. Moreover, the proof of Claim~\ref{cl:caseI} shows that in Case I some vertices are incident only with edges of $E_1$. By Lemma~\ref{lem:shapes}, Case I can thus occur only for graphs of shapes (L) and (P), while by Claim~\ref{cl:caseII}(iv), Case II can occur only for graphs of shape (V). In particular, every connected regular graph $\Gamma$ of shape (B) satisfies $\kappa(\Gamma) = \delta(\Gamma)$, in accordance with the theorem of Liang and Meng~\cite{LiangMeng2007}.
\end{remark}

\subsection{Proof of Theorem~\ref{thm:onemodsix}}\label{sec:onemodsix}

Recall that in Theorem~\ref{thm:onemodsix}, we have $d = 6t+1$ for some $t \ge 2$, and $\Gamma$ is a connected $d$-valent vertex-transitive graph such that $\Aut(\Gamma)$ has at most two orbits on $\E(\Gamma)$. We need to show that $\kappa(\Gamma) \ge (2d+7)/3 = 4t+3$. Since $\Mbound{d} = 4t+2$, Mader's bound (\ref{eq:Mader}) gives $\kappa(\Gamma) \ge 4t+2$, and so it suffices to show that $\kappa(\Gamma) \ne 4t+2$.

\begin{proof}[Proof of Theorem~\ref{thm:onemodsix}]
Let $\kappa = \kappa(\Gamma)$. As explained above, it suffices to show that $\kappa \ne 4t+2$. Suppose that $\kappa = 4t+2$. Since $\kappa < d$, the graph $\Gamma$ satisfies the assumptions made in the proof of Theorem~\ref{thm:vertex}, and we use the notation introduced there. In particular, $G = \Aut(\Gamma)$, $A$ is a $\kappa$-atom of $\Gamma$ with $a = |A|$, $E_1$ and $E_2$ are the two orbits of $G$ on $\E(\Gamma)$ described in Claim~\ref{cl:split}, and $U$ is the union of all $\kappa$-atoms of $\Gamma$. Since $\Gamma$ is vertex-transitive, Claim~\ref{cl:caseI} shows that we are in Case II, that is, every edge of $E_1$ has both end-vertices in $U$. By Claim~\ref{cl:caseII}(i), the $\kappa$-atoms thus form a $G$-invariant partition of $\V(\Gamma)$. Let $m$ and $b$ be as in Claim~\ref{cl:caseII}.

\begin{claim}\label{cl:size}
We have $a = 2t+1$ and $m = 2$.
\end{claim}

To prove Claim~\ref{cl:size}, note that $\kappa = ma$ with $m \ge 2$ by Claim~\ref{cl:caseII}(ii), and so $a =\kappa/m \le \kappa/2 = 2t+1$, while (\ref{eq:a}) implies that $a \ge d+1-\kappa = 2t$. If $a = 2t$, then $2t$ divides $\kappa = 4t+2$ and thus also $2$, contradicting $t \ge 2$. Hence $a = 2t+1$ and $m = 2$. This proves Claim~\ref{cl:size}.

\begin{claim}\label{cl:valent}
The subgraph induced by $A$ is $2t$-valent, and therefore a complete graph.
\end{claim}

To prove Claim~\ref{cl:valent}, note that since $G$ is transitive on $\V(\Gamma)$ and preserves the partition of $\V(\Gamma)$ into $\kappa$-atoms, the setwise stabiliser of $A$ in $G$ is transitive on $A$, and so the subgraph induced by $A$ is $k$-valent for some integer $k$. A vertex of $A$ has at most $|N(A)| = \kappa$ neighbours outside $A$, and so $2t-1 = d - \kappa \le k \le a-1 = 2t$, that is, $k \in \{2t-1, 2t\}$. Since a $k$-valent graph with $a = 2t+1$ vertices has $ak/2$ edges, the integer $k$ is even, and hence $k = 2t$. This proves Claim~\ref{cl:valent}.

By Claim~\ref{cl:valent}, every vertex of $A$ has exactly $d - 2t = 4t+1$ neighbours outside $A$, and so
$$
|\partial A| = (2t+1)(4t+1)
$$
is odd. On the other hand, $|\partial A| = mb = 2b$ by Claims~\ref{cl:caseII}(iii) and~\ref{cl:size}. This contradiction shows that $\kappa \ne 4t+2$, which completes the proof of Theorem~\ref{thm:onemodsix}.
\end{proof}

\section{Sharpness of the results}\label{sec:examples}

In this section we present examples showing that our results are sharp and that some of their assumptions cannot be omitted. We first fix some notation. For a graph $\Gamma$ and an integer $c \ge 1$, let $c\Gamma$ denote the disjoint union of $c$ copies of $\Gamma$, and let $\bK_t$ denote the graph with $t$ vertices and no edges. The {\em join} of vertex-disjoint graphs $\Gamma_1, \ldots, \Gamma_r$ is obtained from their disjoint union by adding all the edges between $\V(\Gamma_i)$ and $\V(\Gamma_j)$ for $i \ne j$; for $r = 2$ it is denoted by $\Gamma_1 \vee \Gamma_2$. The {\em lexicographic product} $\Gamma_1[\Gamma_2]$ has vertex set $\V(\Gamma_1) \times \V(\Gamma_2)$, with $(x,y)$ adjacent to $(x',y')$ if and only if either $x$ is adjacent to $x'$ in $\Gamma_1$, or $x = x'$ and $y$ is adjacent to $y'$ in $\Gamma_2$. In particular, $\K_{c,c}[\Gamma]$ is the join of two copies of $c\Gamma$, and the windmills of Section~\ref{sec:intro} are the graphs $\K_1 \vee c\K_m$.

We will use the following simple observation. Let $\Gamma$ be the join of graphs $\Gamma_1, \ldots, \Gamma_r$, and let $S \subseteq \V(\Gamma)$ be such that $\Gamma - S$ is disconnected. Then
\begin{equation}\label{eq:join}
\V(\Gamma) \setminus S \subseteq \V(\Gamma_i) \hbox{ for some } i \in \{1,\ldots,r\}.
\end{equation}
To see this, observe that if $\Gamma - S$ contained a vertex $u \in \V(\Gamma_i)$ and a vertex $w \in \V(\Gamma_j)$ with $i \ne j$, then $u$ and $w$ would be adjacent and every other vertex of $\Gamma - S$ would be adjacent to $u$ or to $w$, implying that $\Gamma - S$ is connected.

\subsection{Windmills}\label{sec:windmills}

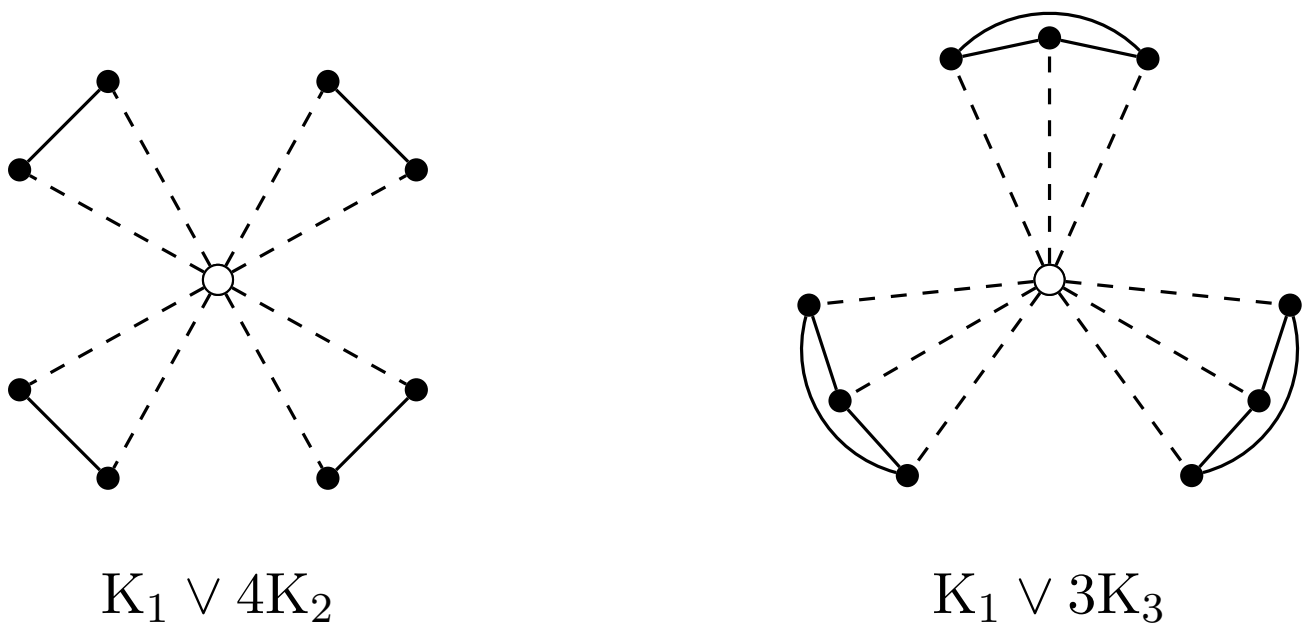
\begin{figure}[ht]
\begin{center}
\begin{tikzpicture}[
    v/.style={circle, draw, fill=black, inner sep=1.4pt},
    hub/.style={circle, draw, fill=white, inner sep=2pt},
    blade/.style={semithick},
    spoke/.style={semithick, dashed}]
\begin{scope}[shift={(0,0)}]
  \node[hub] (z) at (0,0) {};
  \foreach \j in {0,...,3} {
    \pgfmathsetmacro{\t}{45+90*\j}
    \node[v] (a\j) at (\t-16:1.5) {};
    \node[v] (b\j) at (\t+16:1.5) {};
    \draw[spoke] (z) -- (a\j);
    \draw[spoke] (z) -- (b\j);
    \draw[blade] (a\j) -- (b\j);
  }
  \node[hub] at (0,0) {};
  \node at (0,-2.1) {$\K_1 \vee 4\K_2$};
\end{scope}
\begin{scope}[shift={(5.5,0)}]
  \node[hub] (z) at (0,0) {};
  \foreach \j in {0,...,2} {
    \pgfmathsetmacro{\t}{90+120*\j}
    \node[v] (a\j) at (\t-24:1.6) {};
    \node[v] (b\j) at (\t:1.6) {};
    \node[v] (c\j) at (\t+24:1.6) {};
    \draw[spoke] (z) -- (a\j);
    \draw[spoke] (z) -- (b\j);
    \draw[spoke] (z) -- (c\j);
    \draw[blade] (a\j) -- (b\j) -- (c\j);
    \draw[blade] (a\j) to[bend right=45] (c\j);
  }
  \node[hub] at (0,0) {};
  \node at (0,-2.1) {$\K_1 \vee 3\K_3$};
\end{scope}
\end{tikzpicture}
\caption{\small{The windmills $\K_1 \vee 4\K_2$ and $\K_1 \vee 3\K_3$. The edges incident with the central vertex (dashed) form one edge orbit, and the remaining edges (solid) form the other.}}
\label{fig:windmills}
\end{center}
\end{figure}

In this subsection we show that the assumption of regularity in Corollary~\ref{cor:2conn} and Theorem~\ref{thm:vertex} cannot be omitted. Let $c, m \ge 2$. The central vertex of the windmill $\K_1 \vee c\K_m$ (see Figure~\ref{fig:windmills}) has valency $cm$, while all other vertices have valency $m$. The wreath product of $\Sym(m)$ and $\Sym(c)$, permuting the copies of $\K_m$ and acting independently within each copy, acts transitively on the edges incident with the central vertex and on the remaining edges, and since the central vertex is the unique vertex of valency $cm$, the windmill has exactly two edge orbits. Its vertex-connectivity is $1$, while its minimum valency is $m$.

\subsection{Hub graphs}\label{sec:hubs}

In this subsection we show that the bound $\kappa(\Gamma) \ge p(d)$ in part (i) of Theorem~\ref{thm:vertex} is sharp. In fact, for every divisor $q$ of $d$ with $2 \le q < d$, we construct a connected $d$-valent graph of shape (P) with exactly two edge orbits and with vertex-connectivity $q$ (Proposition~\ref{prop:hub}). These graphs prove part (i) of Theorem~\ref{thm:sharp}.

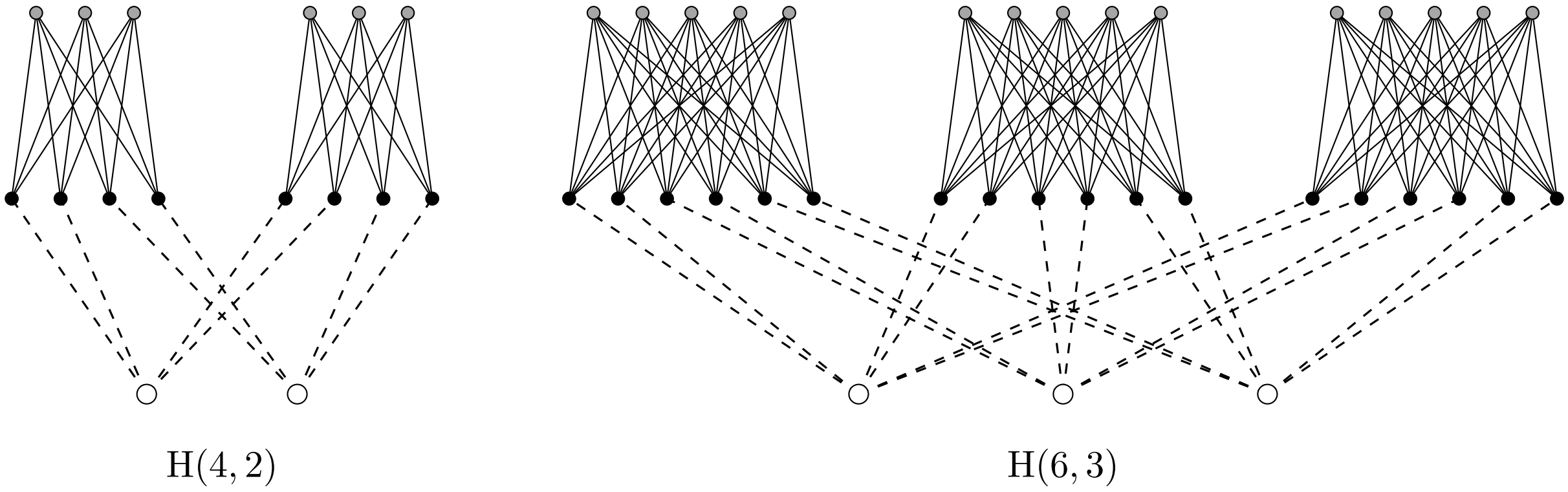
\begin{figure}[ht]
\begin{center}
\begin{tikzpicture}[
    hubv/.style={circle, draw, fill=white, inner sep=2pt},
    midv/.style={circle, draw, fill=black, inner sep=1.3pt},
    outv/.style={circle, draw, fill=black!35, inner sep=1.3pt},
    mo/.style={thin},
    hm/.style={semithick, dashed}]
\draw[mo] (0.000,0.000) -- (0.250,1.900);
\draw[mo] (0.000,0.000) -- (0.750,1.900);
\draw[mo] (0.000,0.000) -- (1.250,1.900);
\draw[mo] (0.500,0.000) -- (0.250,1.900);
\draw[mo] (0.500,0.000) -- (0.750,1.900);
\draw[mo] (0.500,0.000) -- (1.250,1.900);
\draw[mo] (1.000,0.000) -- (0.250,1.900);
\draw[mo] (1.000,0.000) -- (0.750,1.900);
\draw[mo] (1.000,0.000) -- (1.250,1.900);
\draw[mo] (1.500,0.000) -- (0.250,1.900);
\draw[mo] (1.500,0.000) -- (0.750,1.900);
\draw[mo] (1.500,0.000) -- (1.250,1.900);
\draw[hm] (1.380,-2.000) -- (0.000,0.000);
\draw[hm] (1.380,-2.000) -- (0.500,0.000);
\draw[hm] (2.920,-2.000) -- (1.000,0.000);
\draw[hm] (2.920,-2.000) -- (1.500,0.000);
\draw[mo] (2.800,0.000) -- (3.050,1.900);
\draw[mo] (2.800,0.000) -- (3.550,1.900);
\draw[mo] (2.800,0.000) -- (4.050,1.900);
\draw[mo] (3.300,0.000) -- (3.050,1.900);
\draw[mo] (3.300,0.000) -- (3.550,1.900);
\draw[mo] (3.300,0.000) -- (4.050,1.900);
\draw[mo] (3.800,0.000) -- (3.050,1.900);
\draw[mo] (3.800,0.000) -- (3.550,1.900);
\draw[mo] (3.800,0.000) -- (4.050,1.900);
\draw[mo] (4.300,0.000) -- (3.050,1.900);
\draw[mo] (4.300,0.000) -- (3.550,1.900);
\draw[mo] (4.300,0.000) -- (4.050,1.900);
\draw[hm] (1.380,-2.000) -- (2.800,0.000);
\draw[hm] (1.380,-2.000) -- (3.300,0.000);
\draw[hm] (2.920,-2.000) -- (3.800,0.000);
\draw[hm] (2.920,-2.000) -- (4.300,0.000);
\node[midv] at (0.000,0.000) {};
\node[midv] at (0.500,0.000) {};
\node[midv] at (1.000,0.000) {};
\node[midv] at (1.500,0.000) {};
\node[outv] at (0.250,1.900) {};
\node[outv] at (0.750,1.900) {};
\node[outv] at (1.250,1.900) {};
\node[midv] at (2.800,0.000) {};
\node[midv] at (3.300,0.000) {};
\node[midv] at (3.800,0.000) {};
\node[midv] at (4.300,0.000) {};
\node[outv] at (3.050,1.900) {};
\node[outv] at (3.550,1.900) {};
\node[outv] at (4.050,1.900) {};
\node[hubv] at (1.380,-2.000) {};
\node[hubv] at (2.920,-2.000) {};
\node at (2.150,-2.75) {$\Hub(4,2)$};
\draw[mo] (5.700,0.000) -- (5.950,1.900);
\draw[mo] (5.700,0.000) -- (6.450,1.900);
\draw[mo] (5.700,0.000) -- (6.950,1.900);
\draw[mo] (5.700,0.000) -- (7.450,1.900);
\draw[mo] (5.700,0.000) -- (7.950,1.900);
\draw[mo] (6.200,0.000) -- (5.950,1.900);
\draw[mo] (6.200,0.000) -- (6.450,1.900);
\draw[mo] (6.200,0.000) -- (6.950,1.900);
\draw[mo] (6.200,0.000) -- (7.450,1.900);
\draw[mo] (6.200,0.000) -- (7.950,1.900);
\draw[mo] (6.700,0.000) -- (5.950,1.900);
\draw[mo] (6.700,0.000) -- (6.450,1.900);
\draw[mo] (6.700,0.000) -- (6.950,1.900);
\draw[mo] (6.700,0.000) -- (7.450,1.900);
\draw[mo] (6.700,0.000) -- (7.950,1.900);
\draw[mo] (7.200,0.000) -- (5.950,1.900);
\draw[mo] (7.200,0.000) -- (6.450,1.900);
\draw[mo] (7.200,0.000) -- (6.950,1.900);
\draw[mo] (7.200,0.000) -- (7.450,1.900);
\draw[mo] (7.200,0.000) -- (7.950,1.900);
\draw[mo] (7.700,0.000) -- (5.950,1.900);
\draw[mo] (7.700,0.000) -- (6.450,1.900);
\draw[mo] (7.700,0.000) -- (6.950,1.900);
\draw[mo] (7.700,0.000) -- (7.450,1.900);
\draw[mo] (7.700,0.000) -- (7.950,1.900);
\draw[mo] (8.200,0.000) -- (5.950,1.900);
\draw[mo] (8.200,0.000) -- (6.450,1.900);
\draw[mo] (8.200,0.000) -- (6.950,1.900);
\draw[mo] (8.200,0.000) -- (7.450,1.900);
\draw[mo] (8.200,0.000) -- (7.950,1.900);
\draw[hm] (8.660,-2.000) -- (5.700,0.000);
\draw[hm] (8.660,-2.000) -- (6.200,0.000);
\draw[hm] (10.750,-2.000) -- (6.700,0.000);
\draw[hm] (10.750,-2.000) -- (7.200,0.000);
\draw[hm] (12.840,-2.000) -- (7.700,0.000);
\draw[hm] (12.840,-2.000) -- (8.200,0.000);
\draw[mo] (9.500,0.000) -- (9.750,1.900);
\draw[mo] (9.500,0.000) -- (10.250,1.900);
\draw[mo] (9.500,0.000) -- (10.750,1.900);
\draw[mo] (9.500,0.000) -- (11.250,1.900);
\draw[mo] (9.500,0.000) -- (11.750,1.900);
\draw[mo] (10.000,0.000) -- (9.750,1.900);
\draw[mo] (10.000,0.000) -- (10.250,1.900);
\draw[mo] (10.000,0.000) -- (10.750,1.900);
\draw[mo] (10.000,0.000) -- (11.250,1.900);
\draw[mo] (10.000,0.000) -- (11.750,1.900);
\draw[mo] (10.500,0.000) -- (9.750,1.900);
\draw[mo] (10.500,0.000) -- (10.250,1.900);
\draw[mo] (10.500,0.000) -- (10.750,1.900);
\draw[mo] (10.500,0.000) -- (11.250,1.900);
\draw[mo] (10.500,0.000) -- (11.750,1.900);
\draw[mo] (11.000,0.000) -- (9.750,1.900);
\draw[mo] (11.000,0.000) -- (10.250,1.900);
\draw[mo] (11.000,0.000) -- (10.750,1.900);
\draw[mo] (11.000,0.000) -- (11.250,1.900);
\draw[mo] (11.000,0.000) -- (11.750,1.900);
\draw[mo] (11.500,0.000) -- (9.750,1.900);
\draw[mo] (11.500,0.000) -- (10.250,1.900);
\draw[mo] (11.500,0.000) -- (10.750,1.900);
\draw[mo] (11.500,0.000) -- (11.250,1.900);
\draw[mo] (11.500,0.000) -- (11.750,1.900);
\draw[mo] (12.000,0.000) -- (9.750,1.900);
\draw[mo] (12.000,0.000) -- (10.250,1.900);
\draw[mo] (12.000,0.000) -- (10.750,1.900);
\draw[mo] (12.000,0.000) -- (11.250,1.900);
\draw[mo] (12.000,0.000) -- (11.750,1.900);
\draw[hm] (8.660,-2.000) -- (9.500,0.000);
\draw[hm] (8.660,-2.000) -- (10.000,0.000);
\draw[hm] (10.750,-2.000) -- (10.500,0.000);
\draw[hm] (10.750,-2.000) -- (11.000,0.000);
\draw[hm] (12.840,-2.000) -- (11.500,0.000);
\draw[hm] (12.840,-2.000) -- (12.000,0.000);
\draw[mo] (13.300,0.000) -- (13.550,1.900);
\draw[mo] (13.300,0.000) -- (14.050,1.900);
\draw[mo] (13.300,0.000) -- (14.550,1.900);
\draw[mo] (13.300,0.000) -- (15.050,1.900);
\draw[mo] (13.300,0.000) -- (15.550,1.900);
\draw[mo] (13.800,0.000) -- (13.550,1.900);
\draw[mo] (13.800,0.000) -- (14.050,1.900);
\draw[mo] (13.800,0.000) -- (14.550,1.900);
\draw[mo] (13.800,0.000) -- (15.050,1.900);
\draw[mo] (13.800,0.000) -- (15.550,1.900);
\draw[mo] (14.300,0.000) -- (13.550,1.900);
\draw[mo] (14.300,0.000) -- (14.050,1.900);
\draw[mo] (14.300,0.000) -- (14.550,1.900);
\draw[mo] (14.300,0.000) -- (15.050,1.900);
\draw[mo] (14.300,0.000) -- (15.550,1.900);
\draw[mo] (14.800,0.000) -- (13.550,1.900);
\draw[mo] (14.800,0.000) -- (14.050,1.900);
\draw[mo] (14.800,0.000) -- (14.550,1.900);
\draw[mo] (14.800,0.000) -- (15.050,1.900);
\draw[mo] (14.800,0.000) -- (15.550,1.900);
\draw[mo] (15.300,0.000) -- (13.550,1.900);
\draw[mo] (15.300,0.000) -- (14.050,1.900);
\draw[mo] (15.300,0.000) -- (14.550,1.900);
\draw[mo] (15.300,0.000) -- (15.050,1.900);
\draw[mo] (15.300,0.000) -- (15.550,1.900);
\draw[mo] (15.800,0.000) -- (13.550,1.900);
\draw[mo] (15.800,0.000) -- (14.050,1.900);
\draw[mo] (15.800,0.000) -- (14.550,1.900);
\draw[mo] (15.800,0.000) -- (15.050,1.900);
\draw[mo] (15.800,0.000) -- (15.550,1.900);
\draw[hm] (8.660,-2.000) -- (13.300,0.000);
\draw[hm] (8.660,-2.000) -- (13.800,0.000);
\draw[hm] (10.750,-2.000) -- (14.300,0.000);
\draw[hm] (10.750,-2.000) -- (14.800,0.000);
\draw[hm] (12.840,-2.000) -- (15.300,0.000);
\draw[hm] (12.840,-2.000) -- (15.800,0.000);
\node[midv] at (5.700,0.000) {};
\node[midv] at (6.200,0.000) {};
\node[midv] at (6.700,0.000) {};
\node[midv] at (7.200,0.000) {};
\node[midv] at (7.700,0.000) {};
\node[midv] at (8.200,0.000) {};
\node[outv] at (5.950,1.900) {};
\node[outv] at (6.450,1.900) {};
\node[outv] at (6.950,1.900) {};
\node[outv] at (7.450,1.900) {};
\node[outv] at (7.950,1.900) {};
\node[midv] at (9.500,0.000) {};
\node[midv] at (10.000,0.000) {};
\node[midv] at (10.500,0.000) {};
\node[midv] at (11.000,0.000) {};
\node[midv] at (11.500,0.000) {};
\node[midv] at (12.000,0.000) {};
\node[outv] at (9.750,1.900) {};
\node[outv] at (10.250,1.900) {};
\node[outv] at (10.750,1.900) {};
\node[outv] at (11.250,1.900) {};
\node[outv] at (11.750,1.900) {};
\node[midv] at (13.300,0.000) {};
\node[midv] at (13.800,0.000) {};
\node[midv] at (14.300,0.000) {};
\node[midv] at (14.800,0.000) {};
\node[midv] at (15.300,0.000) {};
\node[midv] at (15.800,0.000) {};
\node[outv] at (13.550,1.900) {};
\node[outv] at (14.050,1.900) {};
\node[outv] at (14.550,1.900) {};
\node[outv] at (15.050,1.900) {};
\node[outv] at (15.550,1.900) {};
\node[hubv] at (8.660,-2.000) {};
\node[hubv] at (10.750,-2.000) {};
\node[hubv] at (12.840,-2.000) {};
\node at (10.750,-2.75) {$\Hub(6,3)$};
\end{tikzpicture}
\caption{\small{The hub graphs $\Hub(4,2)$ and $\Hub(6,3)$. The hubs (white) are joined to the middle vertices (black) by the dashed edges, and the middle vertices are joined to the outer vertices (grey) by the solid edges. These two sets of edges are the two edge orbits. Removing the hubs disconnects the graph.}}
\label{fig:hubs}
\end{center}
\end{figure}

Let $d \ge 4$ and let $q$ be a divisor of $d$ with $2 \le q < d$. The {\em hub graph} $\Hub(d,q)$ has the following vertices:
\begin{itemize}
\item $q$ {\em hubs} $h_1, \ldots, h_q$;
\item for every $j \in \{1, \ldots, q\}$, a set $M_j$ of $d$ {\em middle} vertices, partitioned into $q$ sets $M_{j,1}, \ldots, M_{j,q}$ of size $d/q$;
\item for every $j \in \{1, \ldots, q\}$, a set $O_j$ of $d-1$ {\em outer} vertices.
\end{itemize}
For every $j$, every vertex of $M_j$ is adjacent to every vertex of $O_j$, and for every $i$ and $j$, the hub $h_i$ is adjacent to every vertex of $M_{j,i}$. There are no other edges. Thus $\Hub(d,q)$ has $2qd$ vertices, and it is bipartite, with the hubs and the outer vertices on one side and the middle vertices on the other (see Figure~\ref{fig:hubs}).

It is easy to see that $\Hub(d,q)$ is connected and $d$-valent. The obvious permutations of the hubs, of the indices $j$, and within the sets $M_{j,i}$ and $O_j$ generate a group of automorphisms that is transitive on the edges between the hubs and the middle vertices, as well as on the edges between the middle and the outer vertices. Removing the $q$ hubs disconnects $\Hub(d,q)$, and so its vertex-connectivity is at most $q < d$. Hence $\Hub(d,q)$ is not edge-transitive by~\cite[Corollary~1A]{Watkins}, and so it has exactly two edge orbits. Since the hubs are incident only with edges of one orbit and the outer vertices only with edges of the other, $\Hub(d,q)$ has shape (P), with the hubs, the middle vertices and the outer vertices forming its three vertex orbits. In particular, it is not vertex-transitive.

In fact, the vertex-connectivity of $\Hub(d,q)$ equals $q$. Let $S$ be a set of fewer than $q$ vertices, and let $I$ be the set of indices $i$ with $h_i \notin S$. Since $|S| < d-1$, each set $(M_j \cup O_j) \setminus S$ still induces a connected subgraph, and the hub $h_i$ with $i \in I$ is adjacent to it unless $M_{j,i} \subseteq S$. As the sets $M_{j,i}$ are pairwise disjoint and $S$ contains $q - |I|$ hubs, fewer than $|I|$ of the pairs $(i,j)$ with $i \in I$ satisfy $M_{j,i} \subseteq S$. Hence the bipartite graph with parts $I$ and $\{1, \ldots, q\}$, in which $i$ is adjacent to $j$ whenever $M_{j,i} \not\subseteq S$, is obtained from $\K_{|I|,q}$ by removing fewer than $|I|$ edges. Since the edge-connectivity of $\K_{|I|,q}$ is $|I|$, this bipartite graph is connected, and it follows that $\Hub(d,q) - S$ is connected.

We summarise these observations in the following proposition.

\begin{proposition}\label{prop:hub}
Let $d \ge 4$ and let $q$ be a divisor of $d$ with $2 \le q < d$. Then $\Hub(d,q)$ is a connected $d$-valent graph of shape (P) with exactly two edge orbits and with vertex-connectivity $q$. In particular, $\Hub(d,q)$ is not vertex-transitive.
\end{proposition}

\subsection{Lexicographic products}\label{sec:lex}

In this subsection we show that Mader's bound (\ref{eq:Mader}), and hence the bound in part (ii) of Theorem~\ref{thm:vertex}, is attained by vertex-transitive graphs with exactly two edge orbits for every valency $d \equiv 2 \pmod 3$ and for every valency $d \equiv 4 \pmod 6$ with $d \ge 10$. The former proves part (ii) of Theorem~\ref{thm:sharp}, and the latter shows that the analogue of Theorem~\ref{thm:onemodsix} for valencies $d \equiv 4 \pmod 6$ does not hold. We also show that the assumption $d \ge 13$ in Theorem~\ref{thm:onemodsix} cannot be omitted. All these examples are lexicographic products of the form $\K_{c,c}[\Delta]$ (Proposition~\ref{prop:lex}).

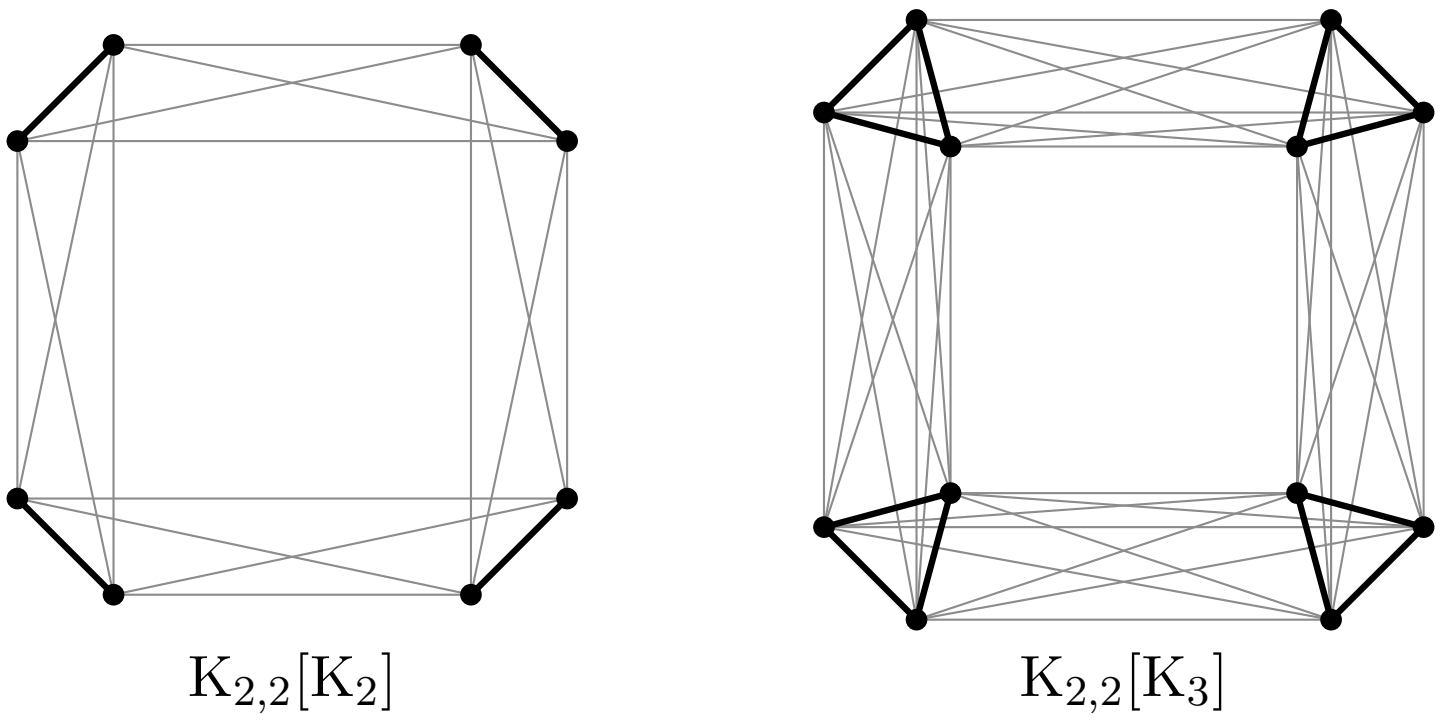
\begin{figure}[ht]
\begin{center}
\begin{tikzpicture}[
    v/.style={circle, draw, fill=black, inner sep=1.3pt},
    inn/.style={very thick},
    btw/.style={thin, black!45}]
\draw[btw] (-1.818,1.182) -- (1.182,1.818);
\draw[btw] (-1.818,1.182) -- (1.818,1.182);
\draw[btw] (-1.182,1.818) -- (1.182,1.818);
\draw[btw] (-1.182,1.818) -- (1.818,1.182);
\draw[btw] (1.182,1.818) -- (1.818,-1.182);
\draw[btw] (1.182,1.818) -- (1.182,-1.818);
\draw[btw] (1.818,1.182) -- (1.818,-1.182);
\draw[btw] (1.818,1.182) -- (1.182,-1.818);
\draw[btw] (1.818,-1.182) -- (-1.182,-1.818);
\draw[btw] (1.818,-1.182) -- (-1.818,-1.182);
\draw[btw] (1.182,-1.818) -- (-1.182,-1.818);
\draw[btw] (1.182,-1.818) -- (-1.818,-1.182);
\draw[btw] (-1.182,-1.818) -- (-1.818,1.182);
\draw[btw] (-1.182,-1.818) -- (-1.182,1.818);
\draw[btw] (-1.818,-1.182) -- (-1.818,1.182);
\draw[btw] (-1.818,-1.182) -- (-1.182,1.818);
\draw[inn] (-1.818,1.182) -- (-1.182,1.818);
\draw[inn] (1.182,1.818) -- (1.818,1.182);
\draw[inn] (1.818,-1.182) -- (1.182,-1.818);
\draw[inn] (-1.182,-1.818) -- (-1.818,-1.182);
\node[v] at (-1.818,1.182) {};
\node[v] at (-1.182,1.818) {};
\node[v] at (1.182,1.818) {};
\node[v] at (1.818,1.182) {};
\node[v] at (1.818,-1.182) {};
\node[v] at (1.182,-1.818) {};
\node[v] at (-1.182,-1.818) {};
\node[v] at (-1.818,-1.182) {};
\node at (0.000,-2.400) {$\K_{2,2}[\K_2]$};
\draw[btw] (3.517,1.371) -- (6.871,1.983);
\draw[btw] (3.517,1.371) -- (6.646,1.146);
\draw[btw] (3.517,1.371) -- (7.483,1.371);
\draw[btw] (4.354,1.146) -- (6.871,1.983);
\draw[btw] (4.354,1.146) -- (6.646,1.146);
\draw[btw] (4.354,1.146) -- (7.483,1.371);
\draw[btw] (4.129,1.983) -- (6.871,1.983);
\draw[btw] (4.129,1.983) -- (6.646,1.146);
\draw[btw] (4.129,1.983) -- (7.483,1.371);
\draw[btw] (6.871,1.983) -- (7.483,-1.371);
\draw[btw] (6.871,1.983) -- (6.646,-1.146);
\draw[btw] (6.871,1.983) -- (6.871,-1.983);
\draw[btw] (6.646,1.146) -- (7.483,-1.371);
\draw[btw] (6.646,1.146) -- (6.646,-1.146);
\draw[btw] (6.646,1.146) -- (6.871,-1.983);
\draw[btw] (7.483,1.371) -- (7.483,-1.371);
\draw[btw] (7.483,1.371) -- (6.646,-1.146);
\draw[btw] (7.483,1.371) -- (6.871,-1.983);
\draw[btw] (7.483,-1.371) -- (4.129,-1.983);
\draw[btw] (7.483,-1.371) -- (4.354,-1.146);
\draw[btw] (7.483,-1.371) -- (3.517,-1.371);
\draw[btw] (6.646,-1.146) -- (4.129,-1.983);
\draw[btw] (6.646,-1.146) -- (4.354,-1.146);
\draw[btw] (6.646,-1.146) -- (3.517,-1.371);
\draw[btw] (6.871,-1.983) -- (4.129,-1.983);
\draw[btw] (6.871,-1.983) -- (4.354,-1.146);
\draw[btw] (6.871,-1.983) -- (3.517,-1.371);
\draw[btw] (4.129,-1.983) -- (3.517,1.371);
\draw[btw] (4.129,-1.983) -- (4.354,1.146);
\draw[btw] (4.129,-1.983) -- (4.129,1.983);
\draw[btw] (4.354,-1.146) -- (3.517,1.371);
\draw[btw] (4.354,-1.146) -- (4.354,1.146);
\draw[btw] (4.354,-1.146) -- (4.129,1.983);
\draw[btw] (3.517,-1.371) -- (3.517,1.371);
\draw[btw] (3.517,-1.371) -- (4.354,1.146);
\draw[btw] (3.517,-1.371) -- (4.129,1.983);
\draw[inn] (3.517,1.371) -- (4.354,1.146);
\draw[inn] (3.517,1.371) -- (4.129,1.983);
\draw[inn] (4.354,1.146) -- (4.129,1.983);
\draw[inn] (6.871,1.983) -- (6.646,1.146);
\draw[inn] (6.871,1.983) -- (7.483,1.371);
\draw[inn] (6.646,1.146) -- (7.483,1.371);
\draw[inn] (7.483,-1.371) -- (6.646,-1.146);
\draw[inn] (7.483,-1.371) -- (6.871,-1.983);
\draw[inn] (6.646,-1.146) -- (6.871,-1.983);
\draw[inn] (4.129,-1.983) -- (4.354,-1.146);
\draw[inn] (4.129,-1.983) -- (3.517,-1.371);
\draw[inn] (4.354,-1.146) -- (3.517,-1.371);
\node[v] at (3.517,1.371) {};
\node[v] at (4.354,1.146) {};
\node[v] at (4.129,1.983) {};
\node[v] at (6.871,1.983) {};
\node[v] at (6.646,1.146) {};
\node[v] at (7.483,1.371) {};
\node[v] at (7.483,-1.371) {};
\node[v] at (6.646,-1.146) {};
\node[v] at (6.871,-1.983) {};
\node[v] at (4.129,-1.983) {};
\node[v] at (4.354,-1.146) {};
\node[v] at (3.517,-1.371) {};
\node at (5.500,-2.400) {$\K_{2,2}[\K_3]$};
\end{tikzpicture}
\caption{\small{The graphs $\K_{2,2}[\K_2]$ and $\K_{2,2}[\K_3]$, of valencies $5$ and $8$ and with vertex-connectivity $4$ and $6$, respectively. The edges within the copies of $\K_2$ and $\K_3$ (thick) form one edge orbit, and the edges between distinct copies (thin) form the other.}}
\label{fig:lex}
\end{center}
\end{figure}

Let $\Delta$ be a vertex-transitive and edge-transitive graph with $n$ vertices and valency $\delta \ge 1$, and let $c \ge 2$ (see Figure~\ref{fig:lex} for two examples). Recall that $\K_{c,c}[\Delta]$ is the join of two copies of $c\Delta$. A vertex has $\delta$ neighbours in its own copy of $\Delta$ and $cn$ neighbours in the other copy of $c\Delta$. By~(\ref{eq:join}), every vertex-cut contains one of the two copies of $c\Delta$, and removing one of them leaves the disconnected graph $c\Delta$. Hence the vertex-connectivity of $\K_{c,c}[\Delta]$ is $cn$. The wreath product of $\Aut(\Delta)$ and $\Aut(\K_{c,c})$ acts on $\K_{c,c}[\Delta]$ transitively on the vertices, on the edges within the copies of $\Delta$ and on the edges between distinct copies of $\Delta$. Since $cn$ is smaller than the valency, $\K_{c,c}[\Delta]$ is not edge-transitive by~\cite[Corollary~1A]{Watkins}, and so these two sets of edges are its edge orbits. We summarise these observations in the following proposition.

\begin{proposition}\label{prop:lex}
Let $\Delta$ be a vertex-transitive and edge-transitive graph with $n$ vertices and valency $\delta \ge 1$, and let $c \ge 2$. Then $\K_{c,c}[\Delta]$ is a connected vertex-transitive $(cn+\delta)$-valent graph with vertex-connectivity $cn$. Moreover, it has exactly two edge orbits, namely the set of edges within the copies of $\Delta$ and the set of edges between distinct copies of $\Delta$.
\end{proposition}

The vertex-connectivity of lexicographic products of vertex-transitive graphs was already determined by Mader~\cite[p.~334]{MaderArch} (see also~\cite[Chapter~25]{HammackImrichKlavzar2011}), and so, apart from the claim about the edge orbits, Proposition~\ref{prop:lex} is not new.

We now list the special cases that we need.

Taking $c = 2$ and $\Delta = \K_r$ with $r \ge 2$, we obtain the graph $\K_{2,2}[\K_r] \cong \C_4[\K_r]$, which is $d$-valent with $d = 3r-1$ and has vertex-connectivity $2r = \Mbound{d}$. The graphs $\C_m[\K_r]$ with $m \ge 4$ were used by Watkins~\cite[Theorem~3]{Watkins} to show that the ratio of the valency to the vertex-connectivity of a connected vertex-transitive graph can be arbitrarily close to $3/2$, and by Mader~\cite[p.~335]{MaderArch} to show that the bound (\ref{eq:Mader}) is attained for every $d \equiv 2 \pmod 3$.

Taking $c = 2$ and $\Delta = \K_{r/2}[\bK_2]$ for an even integer $r \ge 4$, that is, $\K_r$ minus a perfect matching, we obtain a $d$-valent graph with $d = 3r-2$ and with vertex-connectivity $2r = \Mbound{d}$. Since $d \equiv 4 \pmod 6$, the analogue of Theorem~\ref{thm:onemodsix} for valencies $d \equiv 4 \pmod 6$ thus does not hold.

Taking $\Delta = \K_2$, we obtain the $(2c+1)$-valent graph $\K_{c,c}[\K_2]$ with vertex-connectivity $2c$ (these graphs also appear in~\cite[p.~5]{Green1975}). For $c = 3$, this is the $7$-valent graph $\K_{3,3}[\K_2]$ with vertex-connectivity $6$. Since Theorem~\ref{thm:onemodsix} with $d = 7$ would give $\kappa \ge 7$, this graph shows that the assumption $d \ge 13$ in Theorem~\ref{thm:onemodsix} cannot be omitted. It also shows that the bound in Corollary~\ref{cor:vertex} is attained for $d = 7$.

\subsection{Proof of Theorem~\ref{thm:sharp}}\label{sec:sharpproof}

Let $d \ge 4$ and let $q$ be a divisor of $d$ with $2 \le q < d$. By Proposition~\ref{prop:hub}, $\Hub(d,q)$ is a connected $d$-valent graph with exactly two edge orbits that is not vertex-transitive and has vertex-connectivity $q$. This proves part (i).

Suppose now that $d \equiv 2 \pmod 3$, and let $r = (d+1)/3 \ge 2$. By Proposition~\ref{prop:lex} with $c = 2$ and $\Delta = \K_r$, the graph $\K_{2,2}[\K_r]$ is a connected $d$-valent vertex-transitive graph with exactly two edge orbits and with vertex-connectivity $2r = 2(d+1)/3$. This proves part (ii). \qed

\subsection{Necklaces}\label{sec:necklaces}

In this subsection we show that Theorem~\ref{thm:edge} does not hold for graphs with three edge orbits. More precisely, for every $d \ge 3$ we present $d$-valent graphs with exactly three edge orbits and with edge-connectivity $2$ (Proposition~\ref{prop:necklace}), and the smallest of them are the smallest $d$-valent graphs with edge-connectivity smaller than $d$.

The graphs that we use are not new. They are a special case of a construction of Liu and Meng~\cite[Section~1]{LiuMeng2008}, who denote them by $G_k(\K_{d+1} - e)$ and observe that their edge-connectivity is $2$; for valencies $3$ and $4$, they appear in~\cite[Theorems~2.6 and~2.8]{LiuMeng2008} among the regular graphs with two vertex orbits whose edge-connectivity is smaller than the valency. Our contribution is the observation that they have exactly three edge orbits. For integers $d \ge 3$ and $k \ge 2$, let the {\em necklace} $\Neck(d,k)$ be the graph obtained from $k$ copies $B_0, \ldots, B_{k-1}$ of $\K_{d+1}$ minus an edge, where $\{a_i,b_i\}$ denotes the missing edge of $B_i$, by adding the edges $\{b_i, a_{i+1}\}$ for $i \in \ZZ_k$ (with the indices computed modulo $k$). The smallest member $\Neck(3,2)$ thus consists of two copies of $\K_4$ minus an edge, with the two pairs of vertices of valency $2$ joined by two new edges. For $i \in \ZZ_k$, let $M_i = \V(B_i) \setminus \{a_i, b_i\}$, and note that $|M_i| = d-1 \ge 2$. We call the edges $\{b_i, a_{i+1}\}$ {\em connecting edges}, the edges between $\{a_i,b_i\}$ and $M_i$ {\em end edges}, and the edges with both end-vertices in $M_i$ {\em inner edges}.

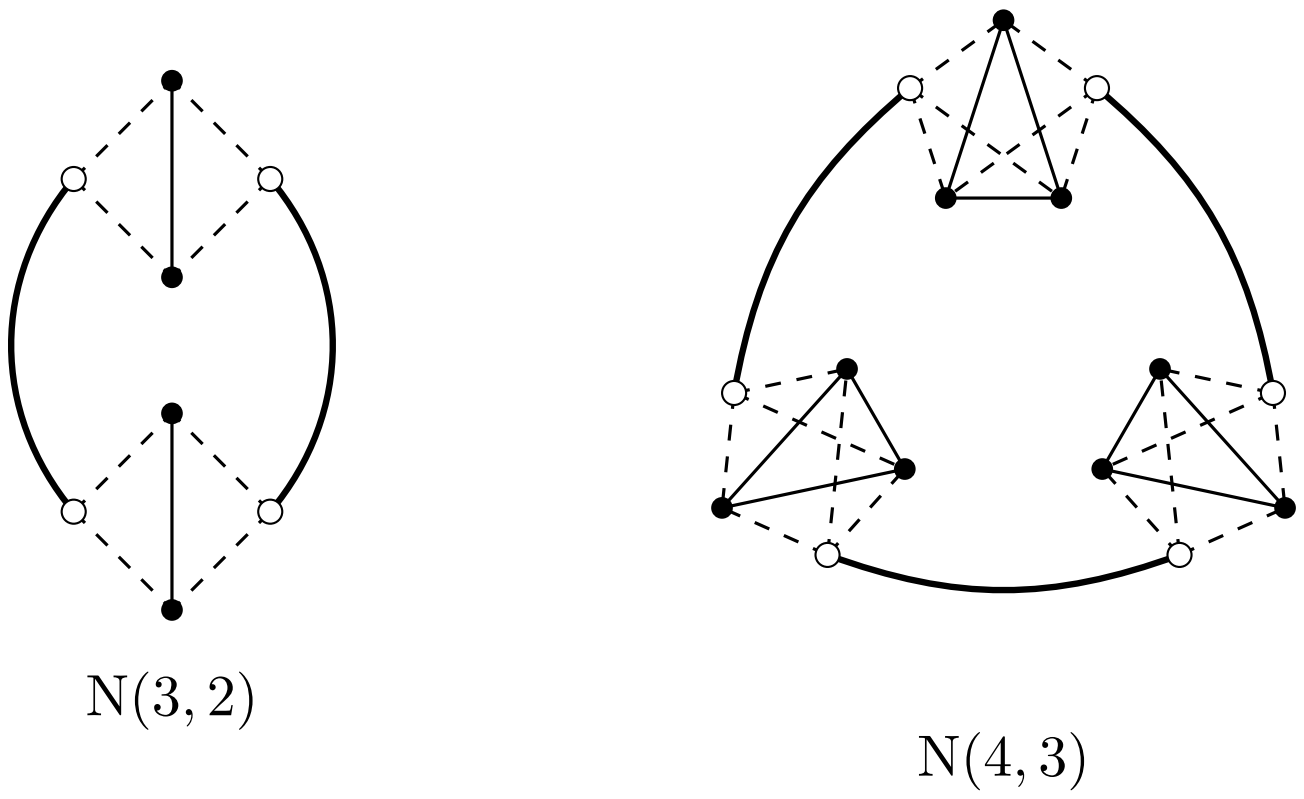
\begin{figure}[ht]
\begin{center}
\begin{tikzpicture}[
    v/.style={circle, draw, fill=black, inner sep=1.3pt},
    ab/.style={circle, draw, fill=white, inner sep=1.6pt},
    inn/.style={semithick},
    endE/.style={semithick, dashed},
    con/.style={very thick}]
\draw[con] (0.650,1.100) to[bend left=40] (0.650,-1.100);
\draw[con] (-0.650,-1.100) to[bend left=40] (-0.650,1.100);
\draw[endE] (-0.650,1.100) -- (0.000,1.750);
\draw[endE] (0.650,1.100) -- (0.000,1.750);
\draw[endE] (-0.650,1.100) -- (0.000,0.450);
\draw[endE] (0.650,1.100) -- (0.000,0.450);
\draw[inn] (0.000,1.750) -- (0.000,0.450);
\draw[endE] (0.650,-1.100) -- (0.000,-1.750);
\draw[endE] (-0.650,-1.100) -- (0.000,-1.750);
\draw[endE] (0.650,-1.100) -- (0.000,-0.450);
\draw[endE] (-0.650,-1.100) -- (0.000,-0.450);
\draw[inn] (0.000,-1.750) -- (0.000,-0.450);
\node[ab] at (-0.650,1.100) {};
\node[ab] at (0.650,1.100) {};
\node[v] at (0.000,1.750) {};
\node[v] at (0.000,0.450) {};
\node[ab] at (0.650,-1.100) {};
\node[ab] at (-0.650,-1.100) {};
\node[v] at (0.000,-1.750) {};
\node[v] at (0.000,-0.450) {};
\node at (0.000,-2.350) {$\Neck(3,2)$};
\draw[con] (6.118,1.701) to[bend left=20] (7.282,-0.315);
\draw[con] (6.664,-1.386) to[bend left=20] (4.336,-1.386);
\draw[con] (3.718,-0.315) to[bend left=20] (4.882,1.701);
\draw[endE] (4.882,1.701) -- (5.500,2.150);
\draw[endE] (6.118,1.701) -- (5.500,2.150);
\draw[endE] (4.882,1.701) -- (5.882,0.974);
\draw[endE] (6.118,1.701) -- (5.882,0.974);
\draw[endE] (4.882,1.701) -- (5.118,0.974);
\draw[endE] (6.118,1.701) -- (5.118,0.974);
\draw[inn] (5.500,2.150) -- (5.882,0.974);
\draw[inn] (5.500,2.150) -- (5.118,0.974);
\draw[inn] (5.882,0.974) -- (5.118,0.974);
\draw[endE] (7.282,-0.315) -- (7.362,-1.075);
\draw[endE] (6.664,-1.386) -- (7.362,-1.075);
\draw[endE] (7.282,-0.315) -- (6.153,-0.818);
\draw[endE] (6.664,-1.386) -- (6.153,-0.818);
\draw[endE] (7.282,-0.315) -- (6.535,-0.156);
\draw[endE] (6.664,-1.386) -- (6.535,-0.156);
\draw[inn] (7.362,-1.075) -- (6.153,-0.818);
\draw[inn] (7.362,-1.075) -- (6.535,-0.156);
\draw[inn] (6.153,-0.818) -- (6.535,-0.156);
\draw[endE] (4.336,-1.386) -- (3.638,-1.075);
\draw[endE] (3.718,-0.315) -- (3.638,-1.075);
\draw[endE] (4.336,-1.386) -- (4.465,-0.156);
\draw[endE] (3.718,-0.315) -- (4.465,-0.156);
\draw[endE] (4.336,-1.386) -- (4.847,-0.818);
\draw[endE] (3.718,-0.315) -- (4.847,-0.818);
\draw[inn] (3.638,-1.075) -- (4.465,-0.156);
\draw[inn] (3.638,-1.075) -- (4.847,-0.818);
\draw[inn] (4.465,-0.156) -- (4.847,-0.818);
\node[ab] at (4.882,1.701) {};
\node[ab] at (6.118,1.701) {};
\node[v] at (5.500,2.150) {};
\node[v] at (5.882,0.974) {};
\node[v] at (5.118,0.974) {};
\node[ab] at (7.282,-0.315) {};
\node[ab] at (6.664,-1.386) {};
\node[v] at (7.362,-1.075) {};
\node[v] at (6.153,-0.818) {};
\node[v] at (6.535,-0.156) {};
\node[ab] at (4.336,-1.386) {};
\node[ab] at (3.718,-0.315) {};
\node[v] at (3.638,-1.075) {};
\node[v] at (4.465,-0.156) {};
\node[v] at (4.847,-0.818) {};
\node at (5.500,-2.750) {$\Neck(4,3)$};
\end{tikzpicture}
\caption{\small{The necklaces $\Neck(3,2)$ and $\Neck(4,3)$. The vertices $a_i$ and $b_i$ are white. The three edge orbits consist of the connecting edges (thick), the end edges (dashed) and the inner edges (solid).}}
\label{fig:necklaces}
\end{center}
\end{figure}

It is easy to see that $\Neck(d,k)$ is a connected $d$-valent graph (see Figure~\ref{fig:necklaces}). Removing the two connecting edges incident with vertices of $B_0$ disconnects $\Neck(d,k)$, while every edge lies on a cycle, and so the edge-connectivity of $\Neck(d,k)$ is $2$. Every permutation of $M_i$ that fixes all the other vertices is an automorphism of $\Neck(d,k)$, and so are the rotation mapping $a_i$, $b_i$ and $M_i$ to $a_{i+1}$, $b_{i+1}$ and $M_{i+1}$, and the reflection mapping $a_i$, $b_i$ and $M_i$ to $b_{-i}$, $a_{-i}$ and $M_{-i}$, respectively. These automorphisms generate a group that is transitive on the connecting edges, on the end edges and on the inner edges. These three sets lie in distinct orbits of $\Aut(\Neck(d,k))$, since a connecting edge lies on no triangle, an end edge on exactly $d-2$ triangles and an inner edge on exactly $d-1$ triangles. We summarise these observations in the following proposition.

\begin{proposition}\label{prop:necklace}
Let $d \ge 3$ and $k \ge 2$. Then $\Neck(d,k)$ is a connected $d$-valent graph with edge-connectivity $2$. Moreover, it has exactly three edge orbits, namely the set of connecting edges, the set of end edges and the set of inner edges.
\end{proposition}

For the necklace $\Neck(d,k)$, the vertex sets of the copies $B_i$ are $\lambda$-fragments with $d+1$ vertices, and hence $\lambda$-atoms by Lemma~\ref{lem:large}. Since they cover all the vertices and the $\lambda$-atoms are pairwise disjoint, these are all the $\lambda$-atoms of $\Neck(d,k)$, and the internal edges form two orbits (the end edges and the inner edges). This is in accordance with the proof of Theorem~\ref{thm:edge}, which shows that if $\lambda(\Gamma) < \delta(\Gamma)$, then the internal edges of $\Gamma$ cannot form a single orbit of $\Aut(\Gamma)$.

By Lemma~\ref{lem:large}, every $d$-valent graph $\Gamma$ with $\lambda(\Gamma) < d$ has at least $2(d+1)$ vertices. Since $\Neck(d,2)$ has exactly $2(d+1)$ vertices, it is a smallest $d$-valent graph with edge-connectivity less than its valency. We remark that the graphs $\Neck(d,2)$ were used by Chartrand~\cite{Chartrand} to show that the bound $\lfloor |\V(\Gamma)|/2 \rfloor$ in his theorem cannot be improved.

\section{Concluding remarks}\label{sec:final}

By Theorem~\ref{thm:sharp}, the bound of Corollary~\ref{cor:vertex} is attained for every valency $d$ that is not a prime and for every prime $d \equiv 5 \pmod 6$, while for $d \in \{2,3\}$ it equals $d$. For $d = 7$, it is attained by the graph $\K_{3,3}[\K_2]$ (see Section~\ref{sec:lex}), and by Corollary~\ref{cor:primes}, it is not attained for any prime $d \equiv 1 \pmod 6$ with $d \ge 13$. For such primes $d$, we do not know the smallest vertex-connectivity of a connected $d$-valent graph with at most two edge orbits. For example, for $d = 13$, Corollary~\ref{cor:primes} gives $\kappa(\Gamma) \ge 11$, while the graph $\K_{6,6}[\K_2]$ of Section~\ref{sec:lex} is $13$-valent with vertex-connectivity $12$. According to the census of graphs with at most four edge orbits~\cite{FewEdgeOrbitCensus}, $12$ is also the smallest vertex-connectivity of a connected $13$-valent graph with exactly two edge orbits on at most $48$ vertices. For other censuses of graphs with a large automorphism group, see, for example,~\cite{PotocnikSpigaVerret2013}.

By Remark~\ref{rem:watkins}, Case I of the proof of Theorem~\ref{thm:vertex} occurs only for graphs of shapes (L) and (P), and the hub graphs of Section~\ref{sec:hubs}, which attain the bound $\kappa(\Gamma) \ge p(d)$, have shape (P). We do not know whether the bound $p(d)$ can be attained by a graph of shape (L). It may thus be worth determining the smallest possible vertex-connectivity of a $d$-valent graph of shape (L). Similarly, by Section~\ref{sec:lex}, there are vertex-transitive graphs with two edge orbits attaining Mader's bound (\ref{eq:Mader}) for every valency $d \equiv 2 \pmod 3$ and for every valency $d \equiv 4 \pmod 6$ with $d \ge 10$, while by Theorem~\ref{thm:onemodsix}, there are no such graphs of valency $d \equiv 1 \pmod 6$ with $d \ge 13$. We have not considered the valencies divisible by $3$.

Finally, for graphs with three edge orbits, neither Theorem~\ref{thm:edge} nor Theorem~\ref{thm:vertex} holds: the necklaces have edge-connectivity $2$, and the $4$-valent graph obtained from two copies of $\K_5$ by subdividing one edge in each copy and identifying the two subdivision vertices has exactly three edge orbits and a cut vertex.

\subsection*{Acknowledgements}

Both authors acknowledge the support of the Slovenian Research and Innovation Agency (ARIS), research programme P1-0294. The second author also acknowledges the support of ARIS, research project N1-0462.

\subsection*{Declaration of generative AI and AI-assisted technologies in the manuscript preparation process}

During the preparation of this work, the authors used Claude (Anthropic) in order to improve the language and presentation of the manuscript, to suggest shorter versions of some of the proofs, to check the arguments, the examples and the bibliographic data, and to produce the TikZ code for the figures. After using this tool, the authors reviewed and edited the content as needed and take full responsibility for the content of the published article.

\bibliographystyle{amcjoucc}
\bibliography{edge_connectivity}

\begin{thebibliography}{10}
\expandafter\ifx\csname urlstyle\endcsname\relax
  \providecommand{\doi}[1]{doi:\discretionary{}{}{}#1}\else
  \providecommand{\doi}{doi:\discretionary{}{}{}\begingroup
  \urlstyle{rm}\Url}\fi

\bibitem{FewEdgeOrbitCensus}
N.~Ba{\v{s}}i{\'c}, Census of graphs with at most four edge orbits, 2026,
  accessed 10 December 2026, \url{https://graphsym.net}.

\bibitem{Chartrand}
G.~Chartrand, A graph-theoretic approach to a communications problem,
  \emph{SIAM J. Appl. Math.} \textbf{14} (1966), 778--781,
  \doi{10.1137/0114065}.

\bibitem{Chvatal1973}
V.~Chv{\'a}tal, Tough graphs and {Hamiltonian} circuits, \emph{Discrete Math.}
  \textbf{5} (1973), 215--228, \doi{10.1016/0012-365X(73)90138-6}.

\bibitem{CioabaGu2016}
S.~M. Cioab\u{a} and X.~Gu, Connectivity, toughness, spanning trees of bounded
  degree, and the spectrum of regular graphs, \emph{Czechoslovak Math. J.}
  \textbf{66} (2016), 913--924, \doi{10.1007/s10587-016-0300-z}.

\bibitem{ConderPisanskiZitnik2017}
M.~D.~E. Conder, T.~Pisanski and A.~\v{Z}itnik, Vertex-transitive graphs and
  their arc-types, \emph{Ars Math. Contemp.} \textbf{12} (2017), 383--413,
  \doi{10.26493/1855-3974.1146.f96}.

\bibitem{Green1975}
A.~C. Green, Structure of vertex-transitive graphs, \emph{J. Combin. Theory
  Ser. B} \textbf{18} (1975), 1--11, \doi{10.1016/0095-8956(75)90055-6}.

\bibitem{HammackImrichKlavzar2011}
R.~Hammack, W.~Imrich and S.~Klav{\v{z}}ar, \emph{Handbook of Product Graphs},
  Discrete Mathematics and its Applications, CRC Press, Boca Raton, FL, 2nd
  edition, 2011.

\bibitem{HellwigVolkmann2008}
A.~Hellwig and L.~Volkmann, Maximally edge-connected and vertex-connected
  graphs and digraphs: A survey, \emph{Discrete Math.} \textbf{308} (2008),
  3265--3296, \doi{10.1016/j.disc.2007.06.035}.

\bibitem{Imrich1979}
W.~Imrich, On the connectivity of {Cayley} graphs, \emph{J. Combin. Theory Ser.
  B} \textbf{26} (1979), 323--326, \doi{10.1016/0095-8956(79)90007-8}.

\bibitem{JacksonJordan2005}
B.~Jackson and T.~Jord{\'a}n, Independence free graphs and vertex connectivity
  augmentation, \emph{J. Combin. Theory Ser. B} \textbf{94} (2005), 31--77.

\bibitem{LehnerVerret2020}
F.~Lehner and G.~Verret, Distinguishing numbers of finite $4$-valent
  vertex-transitive graphs, \emph{Ars Math. Contemp.} \textbf{19} (2020),
  173--187, \doi{10.26493/1855-3974.1849.148}.

\bibitem{LiangMeng2007}
X.~Liang and J.~Meng, Connectivity of connected bipartite graphs with two
  orbits, in: \emph{Computational Science---ICCS 2007}, Springer, volume 4489
  of \emph{Lecture Notes in Computer Science}, 2007 pp. 334--337,
  \doi{10.1007/978-3-540-72588-6_55}.

\bibitem{LiuMeng2008}
F.~Liu and J.~Meng, Edge-connectivity of regular graphs with two orbits,
  \emph{Discrete Math.} \textbf{308} (2008), 3711--3716,
  \doi{10.1016/j.disc.2007.07.040}.

\bibitem{MaderArch}
W.~Mader, {{\"U}ber den Zusammenhang symmetrischer Graphen}, \emph{Arch. Math.}
  \textbf{21} (1970), 331--336, \doi{10.1007/BF01220924}.

\bibitem{MaderAtoms1971}
W.~Mader, {Eine Eigenschaft der Atome endlicher Graphen}, \emph{Arch. Math.}
  \textbf{22} (1971), 333--336, \doi{10.1007/BF01222585}.

\bibitem{Mader}
W.~Mader, {Minimale $n$-fach kantenzusammenh{\"a}ngende Graphen}, \emph{Math.
  Ann.} \textbf{191} (1971), 21--28, \doi{10.1007/BF01433466}.

\bibitem{MalnicNedelaSkoviera2000}
A.~Malni{\v{c}}, R.~Nedela and M.~{\v{S}}koviera, Lifting graph automorphisms
  by voltage assignments, \emph{European J. Combin.} \textbf{21} (2000),
  927--947, \doi{10.1006/eujc.2000.0390}.

\bibitem{NedelaSkoviera1995}
R.~Nedela and M.~{\v{S}}koviera, Atoms of cyclic connectivity in cubic graphs,
  \emph{Math. Slovaca} \textbf{45} (1995), 481--499,
  \url{https://dml.cz/handle/10338.dmlcz/132921}.

\bibitem{PotocnikSpigaVerret2013}
P.~Poto{\v{c}}nik, P.~Spiga and G.~Verret, Cubic vertex-transitive graphs on up
  to 1280 vertices, \emph{J. Symbolic Comput.} \textbf{50} (2013), 465--477,
  \doi{10.1016/j.jsc.2012.09.002}.

\bibitem{TianMengLiang2012}
Y.~Tian, J.~Meng and X.~Liang, On super restricted edge connectivity of half
  vertex transitive graphs, \emph{Graphs Combin.} \textbf{28} (2012), 287--296,
  \doi{10.1007/s00373-011-1035-0}.

\bibitem{Watkins}
M.~E. Watkins, Connectivity of transitive graphs, \emph{J. Combin. Theory}
  \textbf{8} (1970), 23--29, \doi{10.1016/S0021-9800(70)80005-9}.

\bibitem{WyseFigi2020}
I.~Wyse and {Figi the Cat}, On the connectivity of connected bipartite graphs
  with two orbits, 2020, manuscript, Portland State University, 31 May 2020,
  \url{https://web.pdx.edu/~caughman/501%20-%20Wyse.pdf}.

\bibitem{YangEtAl2011}
W.~Yang, Z.~Zhang, X.~Guo, E.~Cheng and L.~Lipt{\'a}k, On the edge-connectivity
  of graphs with two orbits of the same size, \emph{Discrete Math.}
  \textbf{311} (2011), 1768--1777, \doi{10.1016/j.disc.2011.04.016}.

\end{thebibliography}

\end{document}